\documentclass[11pt]{article}
\usepackage[a4paper,hmargin=28mm,vmargin=25mm]{geometry}
\usepackage[T1]{fontenc}
\usepackage{lmodern}
\usepackage{amsmath,amssymb,amsthm,mathrsfs}
\usepackage{authblk,enumitem}
\usepackage{xcolor}
\usepackage[all]{xy}
\usepackage{tikz-cd}
\definecolor{linkink}{RGB}{41,112,184}
\usepackage[colorlinks=true,linkcolor=linkink,
citecolor=linkink,urlcolor=linkink]{hyperref}
\usepackage{microtype}

\setlist[enumerate]{itemsep=2pt}
\makeatletter
\renewcommand{\@seccntformat}[1]{%
  \csname the#1\endcsname.\hspace{0.5em}}
\makeatother

\numberwithin{equation}{section}

\newtheoremstyle{citedresult}
  {\topsep}{\topsep}{\itshape}{}{\bfseries}{}{.5em}
  {\thmname{#1}\thmnumber{ #2}.\thmnote{ \normalfont#3}}

\newtheoremstyle{citeddefinition}
  {\topsep}{\topsep}{\normalfont}{}{\bfseries}{}{.5em}
  {\thmname{#1}\thmnumber{ #2}.\thmnote{ \normalfont#3}}

\theoremstyle{citedresult}
\newtheorem{theorem}{Theorem}[section]
\newtheorem{proposition}[theorem]{Proposition}
\newtheorem{lemma}[theorem]{Lemma}
\newtheorem{corollary}[theorem]{Corollary}

\theoremstyle{citeddefinition}
\newtheorem{definition}[theorem]{Definition}
\newtheorem{remark}[theorem]{Remark}
\newtheorem{example}[theorem]{Example}

\newcommand{\C}{\mathcal C}
\newcommand{\Pp}{\mathcal P}
\newcommand{\G}{\mathcal{GP}}
\newcommand{\En}{\mathrm{Ext}_n}
\newcommand{\Gpd}{\operatorname{\mathcal{G}pd}}
\newcommand{\Gid}{\operatorname{\mathcal{G}id}}
\newcommand{\pd}{\operatorname{pd}}
\newcommand{\Ext}{\operatorname{Ext}}
\newcommand{\Hom}{\operatorname{Hom}}
\newcommand{\add}{\operatorname{add}}
\newcommand{\Mod}{\operatorname{Mod}}
\newcommand{\M}{\mathcal M}

\title{Gorenstein projective objects and ideal
approximation theory in $n$-abelian categories}

\author[a,b]{Zhenggang He}

\author[a]{Jiaqun Wei\thanks{Corresponding author.\newline
E-mail addresses:
\href{mailto:zhenggang_he@163.com}
{\nolinkurl{zhenggang_he@163.com}} (Z. He),
\href{mailto:weijiaqun5479@zjnu.edu.cn}
{\nolinkurl{weijiaqun5479@zjnu.edu.cn}} (J. Wei),\newline
\href{mailto:liudajun@ahpu.edu.cn}
{\nolinkurl{liudajun@ahpu.edu.cn}} (D. Liu).}}

\author[c]{Dajun Liu}

\affil[a]{School of Mathematical Sciences,
Zhejiang Normal University, Jinhua 321004, P. R. China}

\affil[b]{Department of Public Foundation,
Dali Nursing Vocational College, Dali 671006, P. R. China}

\affil[c]{School of Mathematics-Physics and Finance,
Anhui Polytechnic University, Wuhu 241000, P. R. China}

\date{}
\begin{document}
\maketitle

\begin{abstract}
Let $\C$ be an $n$-abelian category with enough
projective and injective $n$-blocks.
In this paper, we study Gorenstein projective
dimension, approximations and $n$-ideal cotorsion
pairs in $\C$ without using any embedding into
an abelian category.
We first show that any $M\in\C$ with $\Gpd M<\infty$
admits a right Gorenstein projective approximation.
For $n\geq 2$ and any such $M$, we give some
equivalent characterizations on the existence of
an $n$-exact sequence $X\to P_{n-1}\to\cdots\to P_1
\to G\stackrel{f}{\to}M$ with $\pd X<\infty$
and all $P_i$ projective, where $f$ is a right
Gorenstein projective approximation of $M$.
Moreover, we show that an $n$-ideal cotorsion pair
$(\mathscr I,\mathscr J)$ is complete if and only
if $\mathscr I$ is precovering.
As an application, we obtain a complete hereditary
$n$-ideal cotorsion triple provided that
$\Gpd M<\infty$ and $\Gid M<\infty$
for any $M\in\C$.
\end{abstract}


\medskip


\section{Introduction}\label{sec:introduction}

\quad~In the higher Auslander--Reiten theory of Iyama
\cite{Iyama}, $n$-cluster tilting subcategories play
an important role. Motivated by the homological
properties of $n$-cluster tilting subcategories,
Jasso \cite{Jasso} introduced the notions of
$n$-abelian categories and $n$-exact categories.
He showed that any $n$-cluster tilting subcategory
of an abelian category is $n$-abelian.
Conversely, Ebrahimi and Nasr-Isfahani \cite{ENrep}
obtained an embedding theorem for small $n$-abelian
categories. Subsequently, Kvamme \cite{Kvamme} showed
that any $n$-abelian category is equivalent to an
$n$-cluster tilting subcategory of an abelian category.

By means of complete projective resolutions, Enochs
and Jenda \cite{EnochsJenda} extended the notion of
modules of $G$-dimension zero in the sense of Auslander
and Bridger \cite{AuslanderBridger} to that of
Gorenstein projective modules over an arbitrary ring.
Dually, they introduced Gorenstein injective modules.

Let $R$ be a ring and let $M$ be an $R$-module with
$\Gpd_R M<\infty$. Applying the approximation theorem
of Auslander and Buchweitz \cite{AB} to the subcategory
of Gorenstein projective $R$-modules, we obtain two
short exact sequences
\begin{equation}\label{intro:AB}
  0\longrightarrow L\longrightarrow G
  \stackrel{f}{\longrightarrow}M\longrightarrow 0
  \quad\text{and}\quad
  0\longrightarrow M\stackrel{g}{\longrightarrow}L'
  \longrightarrow G'\longrightarrow 0\tag{$\heartsuit$ }
\end{equation}
with $G,G'$ Gorenstein projective and
$\pd_R L,\pd_R L'<\infty$.
Here $f$ is a Gorenstein projective precover of $M$
and $g$ is a left approximation of $M$ by modules
of finite projective dimension.
Moreover, Holm \cite{Holm} showed that if
$\Gpd_R M=m\geq 1$, then the first sequence can be
chosen with $\pd_R L=m-1$.

Let $\Lambda$ be an Artin algebra and let $\M$ be an
$n\mathbb Z$-cluster tilting subcategory of
$\operatorname{mod}\text{-}\Lambda$ (see \cite{EN}).
Asadollahi, Hafezi and Sadeghi \cite{AHS} introduced
the notion of $n\mathbb Z$-Gorenstein projective
modules by means of totally acyclic complexes
$\mathbf P$ of finitely generated projective
$\Lambda$-modules with $Z^{in}(\mathbf P)\in\M$
for any $i\in\mathbb Z$.
Assume that for any $M\in\M$, there exists an integer
$i\geq 0$ such that $\Omega_\Lambda^{in}M$ is
$n\mathbb Z$-Gorenstein projective.
Under this assumption, they showed that any $M\in\M$
admits an $n\mathbb Z$-Gorenstein projective precover
$f:G\to M$ as in the first sequence in
\eqref{intro:AB} with $\pd_\Lambda L<\infty$.

Note that the above short exact sequence is in
$\operatorname{mod}\Lambda$ and the projective
dimension of $L$ is also considered in
$\operatorname{mod}\text{-}\Lambda$.
Assume that $n\geq 2$. Since
$\Ext_\Lambda^1(\M,\M)=0$, any short exact sequence
in $\operatorname{mod}\text{-}\Lambda$ with all its
terms in $\M$ splits. In particular, if $f$ is not
a retraction, then $\ker f\notin\M$.
On the other hand, since $\M$ is $n$-abelian,
$f$ admits an $n$-kernel in $\M$.

It is therefore natural to ask whether the theory
of Gorenstein projective objects and their
approximations can be developed in an $n$-abelian
category itself, without using any embedding into
an abelian category. This is the main purpose of
the present paper.

Let $\C$ be an $n$-abelian category with enough
projective $n$-blocks and enough injective $n$-blocks.
By means of complete projective $n$-resolutions
in $\C$, we introduce Gorenstein projective objects
and study Gorenstein projective dimension and
approximations in $\C$.
In particular, we are interested in the following
questions.

Let $M$ be an object in $\C$ with $\Gpd M<\infty$
and let $n\geq 2$. When does there exist an
$n$-exact sequence in $\C$
\[
  X\longrightarrow M_{n-1}\longrightarrow\cdots
  \longrightarrow M_1\longrightarrow G
  \stackrel{f}{\longrightarrow}M
\]
with $\pd X<\infty$, where $f$ is a right
Gorenstein projective approximation of $M$?
When can we further require that all $M_i$ are
projective?

To see the connection with ideal approximation theory,
let $M$ be an $R$-module with $\Gpd_R M<\infty$.
Applying the second sequence in \eqref{intro:AB}
to a first syzygy $\Omega_R M$, we see that a
morphism $h:\Omega_R M\to N$ factors through a module
of finite projective dimension if and only if
$\Ext_R^1(T,h)=0$ for any Gorenstein projective
$R$-module $T$.

Fu, Guil Asensio, Herzog and Torrecillas \cite{FGHT}
developed ideal approximation theory in exact categories.
For a full additive subcategory $\mathcal X$, denote
by $[\mathcal X]$ the ideal of all morphisms which
factor through an object in $\mathcal X$.
They showed that any complete cotorsion pair
$(\mathcal X,\mathcal Y)$ gives rise to a complete
ideal cotorsion pair $([\mathcal X],[\mathcal Y])$.
In particular, over a left-Gorenstein ring, the
cotorsion triple in \cite{Chen} gives rise to a
complete ideal cotorsion triple whose middle term
consists of all morphisms which factor through
modules of finite projective dimension.

In general, the middle term of a complete ideal
cotorsion triple need not be an object ideal even
if both outer terms are object ideals
(see \cite{EFHO}).
Fu and Herzog \cite{FH} studied when the right
orthogonal of a special precovering ideal is an
object ideal. In their study of ideal balanced
pairs in $n$-exangulated categories, Zhang, Zheng,
Wang and Liu \cite{ZZWL} also considered ideal
cotorsion triples with an object ideal as the
middle term.

The paper is organized as follows.
In Section~\ref{sec:preliminaries}, we recall some
basic facts on $n$-abelian categories and the
$n$-derived functors of Luo \cite{Luo}.

In Section~\ref{sec:objects}, we introduce Gorenstein
projective objects in $\C$  and study their basic
properties. When $\C=\mathcal M$, we recover the
notion of $n\mathbb Z$-Gorenstein projective modules
introduced by Asadollahi, Hafezi and Sadeghi~\cite{AHS}.
We show that the full subcategory $\G$ of Gorenstein
projective objects is closed under direct summands.
Moreover, we obtain a higher analogue of the stability
theorem of Sather-Wagstaff, Sharif and White~\cite{SSW}.

In Section~\ref{sec:approximations}, we study
Gorenstein projective dimension and approximations
in $\C$. We first show that any object $M$ in $\C$
with $\Gpd M<\infty$ admits a right $\G$-approximation.
Assume that $n\geq 2$ and let $M$ be such an object.
For a given right $\G$-approximation $f:G\to M$ of
$M$, we show that there exists an $n$-exact sequence
\[
  X\longrightarrow M_{n-1}\longrightarrow\cdots
  \longrightarrow M_1\longrightarrow G
  \stackrel{f}{\longrightarrow}M
\]
with $\pd X<\infty$ and all $M_i$ projective if and
only if $\En^1(f,N)$ is epic for any $N\in\C$.
Moreover, such an $n$-exact sequence exists for some
right $\G$-approximation of $M$ if and only if $M$
admits a first $n$-syzygy $\Omega_n M\cong G'\oplus X'$
with $G'\in\G$ and $\pd X'<\infty$.
In this case, if $\Gpd M=m\geq 1$, then $\pd X=m-1$.

In Section~\ref{sec:ideals}, we give a version of
Salce's lemma for $n$-ideal cotorsion pairs without
the two closure conditions in \cite{ASIdeal,WW}.  Assume that $\Gpd M<\infty$ and $\Gid M<\infty$ for any
$M\in\C$. We obtain a complete
hereditary $n$-ideal cotorsion triple in $\C$.
For $n\geq 2$, we give a necessary and sufficient
condition for the existence of an $n$-exact sequence
\[
  X\longrightarrow M_{n-1}\longrightarrow\cdots
  \longrightarrow M_1\longrightarrow G
  \stackrel{f}{\longrightarrow}M
\]
with $\pd X<\infty$, where $f$ is a right
$\G$-approximation of $M$. Here the $M_i$ need
not be projective. Finally, if every morphism $f$
in $\C$ satisfying $\En^1(C,f)=0$ for any $C\in\G$
factors through an object of finite projective
dimension, then we obtain higher analogues of the
two short exact sequences in \eqref{intro:AB}
for any object $M$ in $\C$.

\section{Preliminaries}\label{sec:preliminaries}
\quad~In this section, we briefly recall some definitions and basic properties of \(n\)-abelian categories that will be used in the sequel. Throughout this paper, we assume that  $\C$ is an $n$-abelian category with enough projective $n$-blocks and enough injective $n$-blocks. We omit some details here, but the interested reader can find them in \cite{Jasso}.

Let $f\colon A\to B$ be a morphism in $\C$.
A \emph{weak cokernel} of $f$ is a morphism 
$g\colon B\to C$ such that for any $X\in\C$ 
the sequence of abelian groups
\[
\C(C,X)\stackrel{\C(g,X)}\longrightarrow
\C(B,X)\stackrel{\C(f,X)}\longrightarrow
\C(A,X)
\]
is exact. Equivalently, $g$ is a weak cokernel of $f$ 
if $gf=0$ and for each morphism $h\colon B\to X$ 
such that $hf=0$ there exists a (not necessarily unique) 
morphism $p\colon C\to X$ such that $h=pg$. 
These properties are subsumed in the following 
commutative diagram
\[
\xymatrix{
A \ar[r]^{f} \ar[dr]_{0}
& B \ar[r]^{g} \ar[d]^{h}
& C \ar@{-->}[dl]^{p} \\
& X &
}
\]
Clearly, a weak cokernel $g$ of $f$ is a cokernel of $f$ 
if and only if $g$ is an epimorphism. 
The concept of a \emph{weak kernel} is defined dually.

\begin{definition}[{\cite[Definitions~2.2 and~2.4]{Jasso}}]
\label{pre:n-exact}
Let $\C$ be an additive category and 
$f_0\colon A_0\to A_1$ a morphism in $\C$.
An \emph{$n$-cokernel} of $f_0$ is a sequence
\[
(f_1,f_2,\cdots,f_n)\colon
A_1\stackrel{f_1}{\longrightarrow}
A_2\stackrel{f_2}{\longrightarrow}
\cdots\stackrel{f_{n-1}}{\longrightarrow}
A_n\stackrel{f_n}{\longrightarrow}A_{n+1}
\]
such that the induced sequence of abelian groups
\[
0\longrightarrow\C(A_{n+1},B)
\longrightarrow\C(A_n,B)
\longrightarrow\cdots
\longrightarrow\C(A_1,B)
\longrightarrow\C(A_0,B)
\]
is exact for each object $B\in\C$. 
That is, the morphism $f_i$ is a weak cokernel of 
$f_{i-1}$ for all $i=1,2,\cdots,n-1$ and $f_n$ 
is a cokernel of $f_{n-1}$. 
In this case, we say the sequence
\[
A_0\stackrel{f_0}{\longrightarrow}
A_1\stackrel{f_1}{\longrightarrow}
A_2\stackrel{f_2}{\longrightarrow}
\cdots\stackrel{f_{n-1}}{\longrightarrow}
A_n\stackrel{f_n}{\longrightarrow}A_{n+1}
\]
is \emph{right $n$-exact}.

We can define \emph{$n$-kernel} and 
\emph{left $n$-exact} sequence dually. 
The sequence
\[
A_0\stackrel{f_0}{\longrightarrow}
A_1\stackrel{f_1}{\longrightarrow}
A_2\stackrel{f_2}{\longrightarrow}
A_3\stackrel{f_3}{\longrightarrow}
\cdots\stackrel{f_{n-1}}{\longrightarrow}
A_n\stackrel{f_n}{\longrightarrow}A_{n+1}
\]
is called \emph{$n$-exact} if it is both right $n$-exact and left $n$-exact.
\end{definition}

\begin{definition}[{\cite[Definition~3.1]{Jasso}}]\label{pre:n-abelian}
Let $n$ be a positive integer. 
An \emph{$n$-abelian category} is an additive 
category $\C$ which satisfies the following axioms:
\begin{enumerate}
    \item[(A0)] The category $\C$ has split idempotents.

    \item[(A1)] Every morphism in $\C$ has an 
    $n$-kernel and an $n$-cokernel.

    \item[(A2)] For every monomorphism 
    $f_0\colon A_0\to A_1$ in $\C$, there exists 
    an $n$-exact sequence
    \[
    A_0\stackrel{f_0}{\longrightarrow}
    A_1\stackrel{f_1}{\longrightarrow}
    A_2\stackrel{f_2}{\longrightarrow}
    \cdots\stackrel{f_{n-2}}{\longrightarrow}
    A_{n-1}\stackrel{f_{n-1}}{\longrightarrow}
    A_n\stackrel{f_n}{\longrightarrow}A_{n+1}.
    \]

    \item[$\mathrm{(A2)}^{\mathrm{op}}$] 
    For every epimorphism 
    $g_n\colon B_n\to B_{n+1}$ in $\C$, there exists 
    an $n$-exact sequence
    \[
    B_0\stackrel{g_0}{\longrightarrow}
    B_1\stackrel{g_1}{\longrightarrow}
    B_2\stackrel{g_2}{\longrightarrow}
    \cdots\stackrel{g_{n-2}}{\longrightarrow}
    B_{n-1}\stackrel{g_{n-1}}{\longrightarrow}
    B_n\stackrel{g_n}{\longrightarrow}B_{n+1}.
    \]
\end{enumerate}
\end{definition}

\begin{remark}\label{pre:equivalent-axioms}
By \cite[Definition~3.1 and Remark~3.2]{Jasso}, axiom \textup{(A2)}
and $\mathrm{(A2)}^{\mathrm{op}}$ admit the following equivalent formulations.

(1) If $f_0\colon A_0\to A_1$ is monic, then for any
$n$-cokernel $(f_1,\ldots,f_n)$ of $f_0$, the sequence
\[
  A_0\stackrel{f_0}{\longrightarrow}A_1
  \longrightarrow\cdots\longrightarrow A_n
  \stackrel{f_n}{\longrightarrow}A_{n+1}
\]
is $n$-exact.

(2) If $g_n\colon B_n\to B_{n+1}$ is epic, then for any
$n$-kernel $(g_0,\ldots,g_{n-1})$ of $g_n$, the sequence
\[
  B_0\stackrel{g_0}{\longrightarrow}B_1
  \longrightarrow\cdots\longrightarrow B_n
  \stackrel{g_n}{\longrightarrow}B_{n+1}
\]
is $n$-exact.
\end{remark}

\begin{remark}
The notion of a $1$-abelian category coincides with 
that of an abelian category in the classical sense. 
Moreover, since every abelian category has split 
idempotents, axiom (A0) in Definition~\ref{pre:n-abelian} 
is automatically satisfied when $n=1$.
\end{remark}

\begin{definition}[{\cite[Definition~2.11]{Jasso}}]
\label{pre:n-pushout}
Let $f^\bullet:\mathbf{X}\to \mathbf{Y}$ be a morphism of
complexes in $\C$ as in the diagram
\[
\xymatrix{
 X_0 \ar[r] \ar[d]_{f_0} & X_1 \ar[r] \ar[d]_{f_1}
  & \cdots \ar[r] & X_n \ar[d]^{f_n} \\
 Y_0 \ar[r] & Y_1 \ar[r] & \cdots \ar[r] & Y_n .
}
\]
Write its mapping cone as
\[
X_0 \stackrel{g_0}{\longrightarrow} X_1\oplus Y_0
\stackrel{g_1}{\longrightarrow} \cdots
\longrightarrow X_n\oplus Y_{n-1}
\stackrel{g_n}{\longrightarrow} Y_n .
\]

(1) The diagram is an \emph{$n$-pushout of $\mathbf{X}$ along $f_0$}
if $(g_1,\ldots,g_n)$ is an $n$-cokernel of $g_0$.

(2) The diagram is an \emph{$n$-pullback of $\mathbf{Y}$ along $f_n$}
if $(g_0,\ldots,g_{n-1})$ is an $n$-kernel of $g_n$.
\end{definition}

\begin{proposition}[{\cite[Theorem~3.8, Proposition~4.8, and their duals]{Jasso}}]
\label{pre:n-pushout-pullback}
Let 
\[
X_0\longrightarrow X_1\longrightarrow\cdots\longrightarrow
X_n\longrightarrow X_{n+1}
\] be an $n$-exact sequence in $\C$.

(1) For any morphism $f_0:X_0\longrightarrow Y_0$, there exists
a commutative diagram
\[
\xymatrix{
X_0 \ar[r] \ar[d]_{f_0} & X_1 \ar[r] \ar[d]_{f_1}
  & \cdots \ar[r] & X_n \ar[r] \ar[d]_{f_n}
  & X_{n+1} \ar@{=}[d] \\
Y_0 \ar[r] & Y_1 \ar[r] & \cdots \ar[r] & Y_n \ar[r] & X_{n+1}
}
\]
with an $n$-exact bottom row. In any such diagram, the first $n$
squares form an $n$-pushout along $f_0$, and the mapping cone of
these squares is an $n$-exact sequence.

(2) For any morphism $f_{n+1}:Y_{n+1}\longrightarrow X_{n+1}$,
there exists a commutative diagram
\[
\xymatrix{
X_0 \ar[r] \ar@{=}[d] & Y_1 \ar[r] \ar[d]_{f_1}
  & \cdots \ar[r] & Y_n \ar[r] \ar[d]_{f_n}
  & Y_{n+1} \ar[d]^{f_{n+1}} \\
X_0 \ar[r] & X_1 \ar[r] & \cdots \ar[r] & X_n \ar[r] & X_{n+1}
}
\]
with an $n$-exact top row. In any such diagram, the last $n$
squares form an $n$-pullback along $f_{n+1}$, and the mapping cone
of these squares is an $n$-exact sequence.
\end{proposition}

\begin{definition}[{%
  \cite[Definition~3.11]{Jasso} and
  \cite[Section~4.1]{Luo}%
}]
\label{pre:projective-objects}
Let $\C$ be an $n$-abelian category.

(1) An object $P\in\C$ is called \emph{projective} if, for any
$n$-exact sequence
\[
 A_0\longrightarrow\cdots\longrightarrow A_n
 \stackrel{f_n}{\longrightarrow}A_{n+1}
\]
and any morphism $g:P\to A_{n+1}$, there is a morphism
$h:P\to A_n$ such that $f_n\circ h=g$.
We denote the full subcategory of projective objects in $\C$ by $\Pp$. Dually, the full subcategory of injective objects in $\C$ is denoted by $\mathcal{I}$.

(2) We say that $\C$ \emph{has enough projective $n$-blocks}
if, for any $X\in\C$, there is an $n$-exact sequence
\[
  0\longrightarrow K\longrightarrow P_{n-1}\longrightarrow\cdots
  \longrightarrow P_0\longrightarrow X\longrightarrow 0
\]
with $P_i\in\Pp$ for $0\leq i<n$. We call such a sequence a
\emph{projective $n$-block}. The notions of an \emph{injective
$n$-block} and of having \emph{enough injective $n$-blocks}
are defined dually.
\end{definition}

\begin{definition}[{\cite[Section~4.1]{Luo}}]
\label{pre:projective-resolution}
Let $X$ be an object of $\C$. A \emph{projective $n$-resolution} of $X$
is a complex $\mathbf{P}\longrightarrow X$:
\[
 \cdots\longrightarrow P_2
 \stackrel{d_2}{\longrightarrow}P_1
 \stackrel{d_1}{\longrightarrow}P_0
 \stackrel{d_0}{\longrightarrow}X\longrightarrow 0
\]
with each $P_i$ projective, obtained by splicing projective $n$-blocks
\[
 0\longrightarrow K_{i+1}
 \stackrel{f_{i+1}}{\longrightarrow}P_{in+n-1}
 \longrightarrow\cdots\longrightarrow P_{in}
 \stackrel{g_i}{\longrightarrow}K_i\longrightarrow 0,
 \quad i\geq 0,
\]
where $K_0=X$, $g_0=d_0$, and $d_{in}=f_i\circ g_i$ for $i\geq 1$.

Dually, an injective $n$-coresolution of $Y$ is a complex $ Y\longrightarrow \mathbf{I}$ obtained by splicing injective $n$-blocks.
\end{definition}

For a complex $\mathbf A\colon A_0\to A_1\to\cdots$ in $\C$,
we take $A_0$ in degree zero. For any $B\in\C$, the term
$\C(B,A_i)$ is in degree $i$ in $\C(B,\mathbf A)$, and the term
$\C(A_i,B)$ is in degree $-i$ in $\C(\mathbf A,B)$.

\begin{lemma}[{cf.\ \cite[Corollary~3.3(iii)]{Luo}}]
\label{pre:n-exact-criterion}
If $\C$ has enough projective $n$-blocks, then a complex
\[
A_0\longrightarrow A_1\longrightarrow\cdots
\longrightarrow A_n\longrightarrow A_{n+1}
\] 
in $\C$ is $n$-exact
if and only if the induced sequence of abelian groups
\[
  0\longrightarrow\C(P,A_0)\longrightarrow\C(P,A_1)
  \longrightarrow\cdots\longrightarrow\C(P,A_n)
  \longrightarrow\C(P,A_{n+1})\longrightarrow 0
\]
is exact for any $P\in\Pp$.
\end{lemma}

\begin{proof}
Let $\mathbf A$ denote the complex $ A_0\stackrel{d_0}{\longrightarrow}A_1
  \longrightarrow\cdots\longrightarrow A_n
  \stackrel{d_n}{\longrightarrow}A_{n+1}$
with $A_0$ in degree zero. The forward implication follows from
the definition of an $n$-exact sequence and the projectivity of $P$.

Conversely, assume that $\C(P,\mathbf A)$
is exact for any $P\in\Pp$. We first show that $d_0$ is monic.
Let $f\colon X\to A_0$ be a morphism such that $d_0f=0$.
Since $\C$ has enough projective $n$-blocks, there is an epimorphism
$p\colon P\to X$ with $P\in\Pp$. Then $d_0fp=0$.
Since $\C(P,d_0)$ is  monic, we have $fp=0$. As $p$ is epic,
$f=0$. Thus $d_0$ is monic.

Let $Y$ be an object in $\C$. Since $\C$ has enough projective $n$-blocks,
there exists a projective $n$-block
\[
  L\stackrel{p_n}{\longrightarrow}P_{n-1}
  \stackrel{p_{n-1}}{\longrightarrow}\cdots
  \longrightarrow P_1
  \stackrel{p_1}{\longrightarrow}P_0
  \stackrel{p_0}{\longrightarrow}Y
\]
with $P_i\in\Pp$ for $0\leq i\leq n-1$. Since $(p_{n-1},\ldots,p_0)$ is an $n$-cokernel of $p_n$,
for $0\leq k\leq n-1$ we have a short exact sequence of complexes
\[
  0\longrightarrow\operatorname{Im}\C(p_k,\mathbf A)
  \longrightarrow\C(P_k,\mathbf A)
  \longrightarrow\operatorname{Im}\C(p_{k+1},\mathbf A)
  \longrightarrow 0.
\]
By assumption, $\C(P_k,\mathbf A)$ is exact. From the long exact
cohomology sequence, we have the exact sequence
\[
  0=H^{i-1}\bigl(\C(P_k,\mathbf A)\bigr)
  \to
  H^{i-1}\bigl(\operatorname{Im}\C(p_{k+1},\mathbf A)\bigr)
  \to
  H^i\bigl(\operatorname{Im}\C(p_k,\mathbf A)\bigr)
  \to H^i\bigl(\C(P_k,\mathbf A)\bigr)=0.
\]
Hence 
\[
  H^{i-1}\bigl(\operatorname{Im}\C(p_{k+1},\mathbf A)\bigr)
  \cong H^i\bigl(\operatorname{Im}\C(p_k,\mathbf A)\bigr).
\]
Since $p_0$ is epic, $\C(p_0,\mathbf A)$ is monic. Thus
\[
  H^i\bigl(\C(Y,\mathbf A)\bigr)\cong H^{i}\bigl(\operatorname{Im}\C(p_0,\mathbf A)\bigr)
  \cong H^{i-1}\bigl(\operatorname{Im}\C(p_1,\mathbf A)\bigr)
  \cong\cdots\cong
  H^{i-n}\bigl(\operatorname{Im}\C(p_n,\mathbf A)\bigr).
\]
 Since $d_0$ is monic, the sequence
\[
  0\longrightarrow\operatorname{Im}\C(p_n,A_0)
\longrightarrow
  \operatorname{Im}\C(p_n,A_1)
\]
is exact. Hence $H^0\bigl(\operatorname{Im}\C(p_n,\mathbf A)\bigr)=0$.
Since $\mathbf A$ is zero in negative degrees, we have
$H^i\bigl(\operatorname{Im}\C(p_n,\mathbf A)\bigr)=0$
for any $i\leq 0$. Taking $i=-n,\ldots,0$ in the isomorphism
\[
  H^i\bigl(\operatorname{Im}\C(p_n,\mathbf A)\bigr)
  \cong H^{i+n}\bigl(\C(Y,\mathbf A)\bigr),
\]
we obtain $H^k\bigl(\C(Y,\mathbf A)\bigr)=0$ for $0\leq k\leq n$.
Thus, for any $Y\in\C$, the sequence
\[
  0\longrightarrow\C(Y,A_0)\longrightarrow\C(Y,A_1)
  \longrightarrow\cdots\longrightarrow\C(Y,A_n)
  \stackrel{\C(Y,d_n)}{\longrightarrow}\C(Y,A_{n+1})
\]
is exact. Therefore
$A_0\stackrel{d_0}{\longrightarrow}A_1\longrightarrow\cdots
\longrightarrow A_n$ is an $n$-kernel of $d_n$.

Choose an epimorphism $g\colon P\to A_{n+1}$
with $P\in\Pp$. Since $\C(P,d_n)$ is epic, there exists a morphism
$u\colon P\to A_n$ such that $d_nu=g$. Hence $d_n$ is epic. It follows from Remark~\ref{pre:equivalent-axioms}(2)
that $\mathbf A$ is $n$-exact.
\end{proof}

\begin{definition}\label{pre:relative-ext}
Let $X$ and $Y$ be objects in $\C$.

(1) If we choose a projective $n$-resolution
$\mathbf{P}\to X$ of $X$, then for any integer $k\geq 0$,
the \emph{cohomology group} $\mathbb E_{n,\Pp}^{k}(X,Y)$ is defined as
\[
   \mathrm{Ext}_{n,\Pp}^{k}(X,Y)= H^{kn}\bigl(\C(\mathbf P,Y)\bigr).
\]

(2) If we choose an injective $n$-coresolution
$Y\to\mathbf{I}$ of $Y$, then for any integer $k\geq 0$,
the \emph{cohomology group} $  \mathbb E_{n,\mathcal I}^{k}(X,Y)$ is defined as
\[
  \mathrm{Ext}_{n,\mathcal I}^{k}(X,Y)= H^{kn}\bigl(\C(X,\mathbf I)\bigr).
\]
\end{definition}
By \cite[Lemma~4.1 and Proposition~4.3(i)]{Luo},
the above groups are well defined up to canonical
isomorphism and yield naturally isomorphic additive
bifunctors, both denoted by $\En^k(-,-)$.
For any $k\geq 1$, we have $\En^k(P,Y)=0$ and
$\En^k(X,I)=0$ for any $P\in\Pp$ and $I\in\mathcal I$.

\begin{lemma}\label{intr:balanced}
Let $X_0\longrightarrow X_1\longrightarrow\cdots\longrightarrow
X_n\longrightarrow X_{n+1}$ be an $n$-exact sequence in $\C$.
For any $Y\in\C$, there are natural long exact sequences
\[
\begin{aligned}
0 \to \C(Y,X_0) 
  \to  \cdots 
\to \C(Y,X_{n+1})
\to \En^1(Y,X_0) \to  \cdots \to   \En^1(Y,X_{n+1})
\to  \cdots
\end{aligned}
\]
and
\[
\begin{aligned}
0 \to  \C(X_{n+1},Y) 
  \to \cdots 
  \to  \C(X_0,Y)\to \En^1(X_{n+1},Y) \to \cdots \to \En^1(X_0,Y)
  \to \cdots .
\end{aligned}
\]
\end{lemma}

\begin{proof}
It follows by the same argument as in the proof of
\cite[Theorem~4.5]{Luo}.
\end{proof}

\begin{lemma}\label{pre:factor-through-projective}
Let $f:A\to B$ be a morphism in $\C$.
Then the following statements are equivalent.

(1) $f$ factors through a projective object.

(2) $\En^i(f,X)=0$ for  any $ X\in\C,\; i\geq 1$.

(3) $\En^1(f,X)=0$ for any $X\in\C$.
\end{lemma}

\begin{proof}
$(1)\Rightarrow(2)\Rightarrow(3)$ is clear.

$(3)\Rightarrow(1)$.
Since $\C$ has enough projective $n$-blocks,
there exists an $n$-exact sequence
\[
  K\longrightarrow P_{n-1}\longrightarrow\cdots
  \longrightarrow P_0
  \stackrel{x}{\longrightarrow}B
\]
with all $P_i\in\Pp$.
By Lemma~\ref{intr:balanced}, we have the following
commutative diagram with exact rows
\[
\xymatrix{
  \C(B,P_0) \ar[r] \ar[d]_{\C(f,P_0)}
  & \C(B,B) \ar[r]^{\delta}
    \ar[d]^{\C(f,B)}
  & \En^1(B,K) \ar[d]^{\En^1(f,K)} \\
  \C(A,P_0) \ar[r]^{\C(A,x)}
  & \C(A,B) \ar[r]^{\delta'}
  & \En^1(A,K).
}
\]
Since $\En^1(f,K)=0$, we have
\[
\delta'(f)
  =\delta'(\C(f,B)(1_B))
  =\En^1(f,K)(\delta(1_B))=0.
\]
Hence there exists a morphism $g:A\to P_0$
such that $f=xg$.
\end{proof}

Dually, a morphism $f$ in $\C$ factors through
an injective object if and only if $\En^1(X,f)=0$
for any $X\in\C$.

\section{Gorenstein projective objects}
\label{sec:objects}
\quad~ In this section, we introduce the notion of Gorenstein
projective objects in $\C$ and study some of their
basic properties. We show that the class of Gorenstein
projective objects is closed under direct summands.
We also give some equivalent characterizations of
Gorenstein projective objects.

\begin{definition}\label{intr:n-exact-complex}
An unbounded complex
\[
  \mathbf X\colon \cdots\longrightarrow X_1
  \stackrel{d_1}{\longrightarrow}X_0
  \stackrel{d_0}{\longrightarrow}X_{-1}\longrightarrow\cdots
\]
in $\C$ is called \emph{$n$-exact} if it is obtained by splicing
$n$-exact sequences of the form
\[
  K_{i+1}\stackrel{g_i}{\longrightarrow}X_{in+n-1}
  \longrightarrow\cdots\longrightarrow X_{in}
  \stackrel{f_i}{\longrightarrow}K_i,
  \quad i\in\mathbb Z,
\]
where $d_{in}=g_{i-1}f_i$ for each integer $i$.
\end{definition}

\begin{definition}\label{pre:hom-exact}\label{intr:hom-exact-complex}
Let $\mathcal W$ be a class of objects in $\C$ and let $\mathbf X$
be a complex in $\C$.

(1) The complex $\mathbf X$ is called \emph{$\C(-,\mathcal W)$-exact}
(respectively \emph{$\C(\mathcal W,-)$-exact}) if, for any
$W\in\mathcal W$, the complex of abelian groups $\C(\mathbf X,W)$
(respectively $\C(W,\mathbf X)$) is exact.
For a finite $n$-exact sequence, we adjoin a zero at both ends.

(2) The complex $\mathbf X$ is called
\emph{$\C(-,\mathcal W)$-$n$-exact}
(respectively \emph{$\C(\mathcal W,-)$-$n$-exact})
if it is obtained by splicing $\C(-,\mathcal W)$-exact
(respectively $\C(\mathcal W,-)$-exact) $n$-exact sequences.
\end{definition}
\begin{definition}\label{intr:complete-definition}
\label{intr:higher-gorenstein-projective}
A \emph{complete projective $n$-resolution} is a
$\C(-,\Pp)$-$n$-exact complex
\[
  \mathbf P\colon \cdots\longrightarrow P_1
  \stackrel{d_1}{\longrightarrow}P_0
  \stackrel{d_0}{\longrightarrow}P_{-1}
  \longrightarrow\cdots
\]
in $\C$ such that $P_i$ is projective for each integer $i$.
Thus $\mathbf P$ is obtained by splicing $\C(-,\Pp)$-exact
projective $n$-blocks
\[
  K_{i+1}\stackrel{g_i}{\longrightarrow}P_{in+n-1}
  \longrightarrow\cdots\longrightarrow P_{in}
  \stackrel{f_i}{\longrightarrow}K_i,
  \quad i\in\mathbb Z,
\]
where $d_{in}=g_{i-1}f_i$. The objects $K_i$ are called
\emph{Gorenstein projective}.

Dually, we define \emph{complete injective $n$-coresolutions}
and \emph{Gorenstein injective objects}.
We denote by $\G$ (respectively $\mathcal{GI}$) the full subcategory
of Gorenstein projective (respectively Gorenstein injective)
objects in $\C$.
\end{definition}

\begin{remark}
(1) Every projective object in $\C$ is Gorenstein projective,
as is seen by taking split $n$-exact sequences. It is easy to
see that $\G$ is closed under finite direct sums by taking
direct sums of complete projective $n$-resolutions.
Dually, every injective object in $\C$ is Gorenstein injective
and $\mathcal{GI}$ is closed under finite direct sums.

(2)  When $n=1$ and $\C=R\text{-}\mathrm{Mod}$, we recover the Gorenstein
projective and Gorenstein injective modules of Enochs and
Jenda~\cite{EnochsJenda}. For an Artin algebra $\Lambda$ and an
$n\mathbb Z$-cluster tilting subcategory
$\C\subseteq\operatorname{mod}\text{-}\Lambda$, we have
$\G=n\mathbb Z\text{-}\operatorname{Gprj}\text{-}\C$
in the notation of \cite[Definition~3.2]{AHS}.
\end{remark}

\begin{example}\label{quiver}
Let $k$ be a field and $n\geq 2$. Consider the following quivers
from \cite[Section~2.3]{HKV}.
\[
\begin{aligned}
Q_1=\widetilde A_n &\colon\quad
\xymatrix@C=0.9em@R=1.1em{
  & n \ar[dl]_{\alpha_n} & & 1 \ar[ll]_{\alpha_1} & \\
  {n-1} \ar[drr]_{\alpha_{n-1}}
    & & & & 2 \ar[ul]_{\alpha_2} \\
  & & \cdots \ar[urr]_{\alpha_3} & &
}
\\[1ex]
Q_2=A_{n+1} &\colon\quad
\xymatrix@C=1.7em{
  {(n+1)'} \ar[r]^{\alpha'_{n+1}} &
  {n'} \ar[r]^{\alpha'_n} &
  \cdots \ar[r]^{\alpha'_3} &
  {2'} \ar[r]^{\alpha'_2} & {1'}
}
\end{aligned}
\]
Let $Q=Q_1\cup Q_2$ and $\Lambda=kQ/J^2$, where $J$ is the ideal
of $kQ$ generated by the arrows. We compose paths from right to left.
For $1\leq i\leq n$, let $S_i$ be the simple right $\Lambda$-module
at vertex $i$ of $Q_1$, and let $I$ be the simple right
$\Lambda$-module at vertex $1'$ of $Q_2$. Since $Q_1$ and $Q_2$
are the connected components of $Q$, it follows by duality from
\cite[Propositions~4.2(a) and~4.9(a)]{HKV} that
\[
  \C=\operatorname{add}(\Lambda\oplus S_1\oplus I)
\]
is an $n\mathbb Z$-cluster tilting subcategory of
$\operatorname{mod}\text{-}\Lambda$. By
\cite[Theorem~3.16]{Jasso} and \cite[Theorem~2.2]{AHS},
$\C$ is an $n$-abelian category with enough projectives and enough
injectives, and $\Pp=\operatorname{add}\Lambda$.

For $1\leq i\leq n$, let $P_{i-1}$ be the projective cover of $S_i$.
Since $J^2=0$, we have $\operatorname{rad}P_{i-1}\cong S_{i+1}$,
where $S_{n+1}=S_1$. Hence there is a projective $n$-block in $\C$
\[
  0\longrightarrow S_1\longrightarrow P_{n-1}
  \longrightarrow\cdots\longrightarrow P_0
  \longrightarrow S_1\longrightarrow 0.
\]
The projective modules supported on $Q_1$ are injective, and there
are no nonzero morphisms between modules supported on different
components. Thus this block is $\C(-,\Pp)$-exact. The complex obtained by
splicing copies of this block in both directions is
$\C(-,\Pp)$-$n$-exact. Since its terms are projective, it is
a complete projective $n$-resolution of $S_1$.
Since $\operatorname{rad}P_0\cong S_2$, the module $S_1$
is nonprojective. Hence $S_1\in\G\setminus\Pp$.

On $Q_2$, no arrow starts at $1'$ and the arrow $\alpha'_2$ ends
at $1'$. Thus $I$ is injective and nonprojective. If $I\in\G$,
a complete projective $n$-resolution of $I$ gives a monomorphism
from $I$ to a projective object. This monomorphism splits since $I$
is injective, so $I$ is projective, a contradiction. Hence
$I\notin\G$. Together with $\Pp\subseteq\G$, this shows that $\Pp\subsetneq\G\subsetneq\C$.
\end{example}

\begin{lemma}\label{intr:gp-hom-exact}
Let $M$ be a direct summand of a Gorenstein projective
object in $\C$. Then the following hold.

(1) $\En^i(M,P)=0$ for any $P\in\Pp$ and $i\geq 1$.

(2) Any $n$-exact sequence $M_0\longrightarrow M_1\longrightarrow\cdots
  \longrightarrow M_n\longrightarrow M$
in $\C$ is $\C(-,\Pp)$-exact.
\end{lemma}

\begin{proof}
(1) Let $P$ be an object in $\Pp$. By assumption, there
exists an object $N$ in $\C$ such that $G=M\oplus N$
is Gorenstein projective. Hence there exists a
$\C(-,\Pp)$-exact projective $n$-resolution
\[
  \mathbf P\colon\cdots\longrightarrow P_2
  \longrightarrow P_1\longrightarrow P_0
  \longrightarrow G\longrightarrow 0.
\]
It follows from the definition that
$\En^i(G,P)=0$ for any $i\geq 1$. Since
\[
  \En^i(G,P)\cong\En^i(M,P)\oplus\En^i(N,P),
\]
we have $\En^i(M,P)=0$ for any $i\geq 1$.

(2) Let $P$ be an object in $\Pp$. It follows from
Lemma~\ref{intr:balanced} that the sequence of abelian groups
\[
  0\longrightarrow\C(M,P)\longrightarrow\C(M_n,P)
  \longrightarrow\cdots\longrightarrow\C(M_0,P)
  \longrightarrow\En^1(M,P)
\]
is exact. By (1), we have $\En^1(M,P)=0$. Hence the
given $n$-exact sequence is $\C(-,\Pp)$-exact.
\end{proof}

\begin{proposition}\label{int:automatic-gaps}
Let $X$ be an object in $\C$. Assume that there is a complex
\[
  \mathbf X\colon 0\longrightarrow X
  \stackrel{d_0}{\longrightarrow}P_0
  \stackrel{d_1}{\longrightarrow}P_1
  \stackrel{d_2}{\longrightarrow}P_2
  \longrightarrow\cdots
\]
with all $P_i\in\Pp$. If $\mathbf X$ is both $\C(\Pp,-)$-exact
and $\C(-,\Pp)$-exact, then it is $\C(-,\Pp)$-$n$-exact.
\end{proposition}

\begin{proof}
For any $P\in\Pp$, the $\C(\Pp,-)$-exactness of $\mathbf X$
yields an exact sequence
\[
  0\longrightarrow\C(P,X)\longrightarrow\C(P,P_0)
  \longrightarrow\cdots\longrightarrow\C(P,P_{n-1})
  \longrightarrow\operatorname{Im}\C(P,d_n)\longrightarrow 0.
\]
Let $Y$ be an object in $\C$. Since $\C$ has enough projectives,
there is a projective $n$-block
\[
  L\stackrel{p_n}{\longrightarrow}P'_{n-1}\longrightarrow\cdots
  \longrightarrow P'_0\stackrel{p_0}{\longrightarrow}Y.
\]
By the $n$-kernel property of this block, the sequence of complexes
\[
  0\longrightarrow\C(\mathbf X,L)
  \longrightarrow\C(\mathbf X,P'_{n-1})
  \longrightarrow\cdots\longrightarrow\C(\mathbf X,P'_0)
  \longrightarrow\operatorname{Im}\C(\mathbf X,p_0)
  \longrightarrow 0
\]
is exact in each degree. Then for $0\leq k< n$,
there is a short exact sequence of complexes
\[
  0\longrightarrow\operatorname{Im}\C(\mathbf X,p_{k+1})
  \longrightarrow\C(\mathbf X,P'_k)
  \longrightarrow\operatorname{Im}\C(\mathbf X,p_k)
  \longrightarrow 0.
\]
Since $\C(\mathbf X,P'_k)$ is exact, we have the exact sequence
\[
  0=H^i\bigl(\C(\mathbf X,P'_k)\bigr)
  \to H^i\bigl(\operatorname{Im}\C(\mathbf X,p_k)\bigr)
  \to H^{i+1}\bigl(\operatorname{Im}\C(\mathbf X,p_{k+1})\bigr)
  \to H^{i+1}\bigl(\C(\mathbf X,P'_k)\bigr)=0
\]
by the long exact cohomology sequence. Thus, for $0\leq k<n$
and any integer $i$, we have
\[
  H^i\bigl(\operatorname{Im}\C(\mathbf X,p_k)\bigr)
  \cong H^{i+1}\bigl(\operatorname{Im}\C(\mathbf X,p_{k+1})\bigr).
\]
Since $p_n\colon L\to P'_{n-1}$ is monic, we have
$\operatorname{Im}\C(\mathbf X,p_n)\cong\C(\mathbf X,L)$.
Thus, for $1\leq i<n$, we obtain
\[
  H^{-i}\bigl(\operatorname{Im}\C(\mathbf X,p_0)\bigr)
  \cong H^{1-i}\bigl(\operatorname{Im}\C(\mathbf X,p_1)\bigr)
  \cong\cdots\cong H^{n-i}\bigl(\C(\mathbf X,L)\bigr)=0,
\]
where the last equality holds since $\C(\mathbf X,L)$ is zero
in positive degrees.

Let $P_{-1}=X$. For $1\leq i<n$, let $h\colon P_{i-1}\to Y$
be a morphism such that $hd_{i-1}=0$. Since $P_{i-1}$ is
projective and $p_0$ is epic, there is a morphism $x\colon P_{i-1}\to P'_0$ such that $h=p_0x$. So $h\in\operatorname{Im}\C(P_{i-1},p_0)$, and $h$ is a cocycle
in degree $-i$ of $\operatorname{Im}\C(\mathbf X,p_0)$.
Since $H^{-i}\bigl(\operatorname{Im}\C(\mathbf X,p_0)\bigr)=0$,
there exists $u\in\operatorname{Im}\C(P_i,p_0)$ such that
$h=ud_i$. Then there exists a morphism $y\colon P_i\to P'_0$ such that
$u=p_0y$, and hence $h=p_0yd_i$. Thus $d_i$ is a weak cokernel of $d_{i-1}$ for $1\leq i<n$.
\[
\begin{tikzcd}[column sep=1.3cm, row sep=0.9cm]
  P_{i-2}
    \arrow[r, "d_{i-1}"]
    \arrow[rrr, bend left=25, "0"]
    \arrow[ddrr, "0"']
  & P_{i-1}
    \arrow[rr, "d_i"]
    \arrow[dr, dashed,"x"]
    \arrow[ddr, "h"', pos=0.48]
  & {}
  & P_i
    \arrow[dl, dashed, "y"']
    \arrow[ddl, dashed, "u", pos=0.48]
  \\
  & & P'_0 \arrow[d, "p_0"] &
  \\
  & & Y &
\end{tikzcd}
\]
By \cite[Proposition~3.7]{Jasso} (or axiom~\textup{(A1)} when $n=1$), $d_{n-1}$ has a cokernel
$f_0\colon P_{n-1}\to K_1$. Since $d_nd_{n-1}=0$, there exists
a morphism $g_1\colon K_1\to P_n$ such that $d_n=g_1f_0$.
Let $P$ be an object in $\Pp$. Since $f_0d_{n-1}=0$ and
$d_n=g_1f_0$, we have
\[
  \operatorname{Im}\C(P,d_{n-1})
  \subseteq\ker\C(P,f_0)
  \subseteq\ker\C(P,d_n)
  =\operatorname{Im}\C(P,d_{n-1}).
\]
Thus $\ker\C(P,f_0)=\ker\C(P,d_n)$. Let $a\colon P\to K_1$ be a morphism such that $g_1a=0$.
Since $P$ is projective and $f_0$ is epic, there exists a morphism
$b\colon P\to P_{n-1}$ such that the following diagram is commutative:
\[
\begin{tikzcd}[row sep=2.6em, column sep={3em,between origins}]
  & P_{n-1} \arrow[rr,"d_n"] \arrow[dr,"f_0"]
    & & P_n \\
  P \arrow[ur,"b"] \arrow[rr,"a"]
    & & K_1 \arrow[ur,"g_1"'] &
\end{tikzcd}
\]
Then $d_nb=g_1a=0$, so $b\in\ker\C(P,d_n)=\ker\C(P,f_0)$.
Hence $a=f_0b=0$, and $\C(P,g_1)$ is monic.
Since $d_n=g_1f_0$ and $\C(P,f_0)$ is epic, we have
$\operatorname{Im}\C(P,g_1)=\operatorname{Im}\C(P,d_n)$.  It follows from  $\C(P,f_0)$ is epic that the sequence
\[
  X\stackrel{d_0}{\longrightarrow}P_0
  \longrightarrow\cdots\longrightarrow P_{n-1}
  \stackrel{f_0}{\longrightarrow}K_1
\]
is $n$-exact by  Lemma \ref{pre:n-exact-criterion}. Since $\C(d_0,P)$ is epic for any $P\in\Pp$, the sequence
$X\to P_0\to\cdots\to P_{n-1}\to K_1$ is a
$\C(-,\Pp)$-exact projective $n$-block.

For any $P\in\Pp$, since $f_0$ is a cokernel of $d_{n-1}$
and $\C(\mathbf X,P)$ is exact, $\C(f_0,P)$ is monic and
\[
  \operatorname{Im}\C(f_0,P)
  =\ker\C(d_{n-1},P)
  =\operatorname{Im}\C(d_n,P).
\]
Since $\C(d_n,P)=\C(f_0,P)\C(g_1,P)$, it follows that
$\C(g_1,P)$ is epic and $\ker\C(g_1,P)=\ker\C(d_n,P)$.
Thus the complex
\[
  0\longrightarrow K_1\stackrel{g_1}\longrightarrow P_n
  \stackrel{d_{n+1}}\longrightarrow P_{n+1}\longrightarrow\cdots
\]
is both $\C(\Pp,-)$-exact and $\C(-,\Pp)$-exact.
By induction, $\mathbf X$ is obtained by splicing
$\C(-,\Pp)$-exact projective $n$-blocks.
\end{proof}

Let $M$ be an object in $\C$. A \emph{$\Pp$-resolution} of $M$
is a $\C(\Pp,-)$-exact complex
$\cdots\to P_1\to P_0\to M\to 0$ with all $P_i\in\Pp$.
Dually, a \emph{$\Pp$-coresolution} of $M$ is a
$\C(-,\Pp)$-exact complex
$0\to M\to P_0\to P_1\to\cdots$ with all $P_i\in\Pp$.

\begin{lemma}\label{int:resolution-replacement}
Let $M$ be an object in $\C$. Assume that there is a complex
\[
  \cdots\longrightarrow M_2
  \stackrel{d_2}{\longrightarrow}M_1
  \stackrel{d_1}{\longrightarrow}M_0
  \stackrel{d_0}{\longrightarrow}M\longrightarrow 0
\]
which is both $\C(\Pp,-)$-exact and $\C(-,\Pp)$-exact.
If $M_i$ has a $\C(-,\Pp)$-exact $\Pp$-resolution for any
$i\geq 0$, then $M$ has a $\C(-,\Pp)$-exact $\Pp$-resolution.
\end{lemma}

\begin{proof}
For $k\geq 0$, let $\mathbf M_k$ be the complex
\[
  0\longrightarrow M_k\longrightarrow\cdots
  \longrightarrow M_0\longrightarrow 0,
\]
where $\mathbf M_0$ is the complex
$0\longrightarrow M_0\longrightarrow 0$.
We construct by induction a chain map
$\pi_k^\bullet\colon\mathbf P_k\to\mathbf M_k$
such that $\mathbf P_k$ consists of projective objects and
the mapping cone of $\pi_k^\bullet$ is both $\C(\Pp,-)$-exact
and $\C(-,\Pp)$-exact.

For $k=0$, take the $\C(-,\Pp)$-exact $\Pp$-resolution
\[
  \cdots\longrightarrow P_2
  \stackrel{p_2}{\longrightarrow}P_1
  \stackrel{p_1}{\longrightarrow}P_0
  \stackrel{p_0}{\longrightarrow}M_0\longrightarrow 0
\]
of $M_0$. Then we have the chain map
\[
\begin{tikzcd}[column sep=2em,row sep=2em]
  \mathbf P_0 \arrow[d,"\pi_0^\bullet"']
  & \cdots \arrow[r]
  & P_2 \arrow[r,"p_2"] \arrow[d,"0"]
  & P_1 \arrow[r,"p_1"] \arrow[d,"0"]
  & P_0 \arrow[r] \arrow[d,"p_0"]
  & 0 \arrow[d,equal] \\
  \mathbf M_0
  & \cdots \arrow[r]
  & 0 \arrow[r]
  & 0 \arrow[r]
  & M_0 \arrow[r]
  & 0
\end{tikzcd}
\]
with the following $\C(\Pp,-)$-exact and $\C(-,\Pp)$-exact mapping cone
\[
  \cdots\longrightarrow P_2
  \stackrel{-p_2}{\longrightarrow}P_1
  \stackrel{-p_1}{\longrightarrow}P_0
  \stackrel{p_0}{\longrightarrow}M_0\longrightarrow 0.
\]
Suppose that, for some $k\geq 0$, we have constructed the chain map
\[
\begin{tikzcd}[column sep=2em,row sep=2em]
  \mathbf P_k \arrow[d,"\pi_k^\bullet"']
  & \cdots \arrow[r]
  & P_k^{k+1} \arrow[r,"\partial_k^{k+1}"] \arrow[d,"0"]
  & P_k^k \arrow[r,"\partial_k^k"] \arrow[d,"\pi_k^k"]
  & P_k^{k-1} \arrow[r] \arrow[d,"\pi_k^{k-1}"]
  & \cdots \\
  \mathbf M_k
  & \cdots \arrow[r]
  & 0 \arrow[r]
  & M_k \arrow[r,"d_k"]
  & M_{k-1} \arrow[r]
  & \cdots ,
\end{tikzcd}
\]
where  $M_i=P_k^i=0$ for $i<0$.
For $k=0$, the arrow labelled $d_k$ in $\mathbf M_k$ is $M_0\to 0$.
By the induction hypothesis, its mapping cone
\[
  \cdots\longrightarrow P_k^{k+1}
  \xrightarrow{\;-\partial_k^{k+1}\;} P_k^k
  \xrightarrow{\;\left[\begin{smallmatrix}
    \pi_k^k\\ -\partial_k^k
  \end{smallmatrix}\right]\;}
  M_k\oplus P_k^{k-1}
  \xrightarrow{\;\left[\begin{smallmatrix}
    d_k & \pi_k^{k-1}\\
    0   & -\partial_k^{k-1}
  \end{smallmatrix}\right]\;}
  M_{k-1}\oplus P_k^{k-2}\longrightarrow\cdots
\]
is both $\C(\Pp,-)$-exact and $\C(-,\Pp)$-exact.
Take the $\C(-,\Pp)$-exact $\Pp$-resolution
\[
  \cdots\longrightarrow P'_2
  \stackrel{p'_2}{\longrightarrow}P'_1
  \stackrel{p'_1}{\longrightarrow}P'_0
  \stackrel{p'_0}{\longrightarrow}M_{k+1}\longrightarrow 0
\]
of $M_{k+1}$. Note that we have
\[
  \left[\begin{smallmatrix}
    d_k & \pi_k^{k-1}\\
    0   & -\partial_k^{k-1}
  \end{smallmatrix}\right]
  \left[\begin{smallmatrix}d_{k+1}p'_0\\0\end{smallmatrix}\right]
  =0\in\C(P'_0,M_{k-1}\oplus P_k^{k-2}).
\]
Then the morphism
$\left[\begin{smallmatrix}d_{k+1}p'_0\\0\end{smallmatrix}\right]
\colon P'_0\to M_k\oplus P_k^{k-1}$
is in
$\ker\C\left(P'_0,\left[\begin{smallmatrix}
    d_k & \pi_k^{k-1}\\
    0   & -\partial_k^{k-1}
  \end{smallmatrix}\right]\right)$.
So there exists a morphism
$f_0\colon P'_0\to P_k^k$ such that
$\left[\begin{smallmatrix}
    \pi_k^k\\-\partial_k^k
  \end{smallmatrix}\right]f_0
  =
  \left[\begin{smallmatrix}d_{k+1}p'_0\\0\end{smallmatrix}\right]$.
Hence
\[
  \left[\begin{smallmatrix}
    \pi_k^k\\-\partial_k^k
  \end{smallmatrix}\right]f_0p'_1
  =
  \left[\begin{smallmatrix}
    d_{k+1}p'_0p'_1\\0
  \end{smallmatrix}\right]
  =0\in\C(P'_1,M_k\oplus P_k^{k-1}).
\]
By $\C(P'_1,-)$-exactness, there exists a morphism
$f_1\colon P'_1\to P_k^{k+1}$ such that
$\partial_k^{k+1}f_1=f_0p'_1$.
In the same way, we obtain morphisms
$f_i\colon P'_i\to P_k^{k+i}$ such that
$\partial_k^{k+i}f_i=f_{i-1}p'_i$ for $i\geq 1$.
Thus we have the following commutative diagram
\[
\begin{tikzcd}[column sep=2em,row sep=2em]
  \cdots \arrow[r]
  & P'_2 \arrow[r,"p'_2"] \arrow[d,dashed,"f_2"]
  & P'_1 \arrow[r,"p'_1"] \arrow[d,dashed,"f_1"]
  & P'_0 \arrow[r,"p'_0"] \arrow[d,dashed,"f_0"]
  & M_{k+1} \arrow[d,"d_{k+1}"] \\
  \cdots \arrow[r]
  & P_k^{k+2} \arrow[r,"\partial_k^{k+2}"]
  & P_k^{k+1} \arrow[r,"\partial_k^{k+1}"]
  & P_k^k \arrow[r,"\pi_k^k"]
  & M_k .
\end{tikzcd}
\]
Let $\mathbf P_{k+1}$ be the complex
\[
  \cdots\longrightarrow P_k^{k+2}\oplus P'_1
  \xrightarrow{\;\left[\begin{smallmatrix}
    \partial_k^{k+2} & f_1\\
    0                & -p'_1
  \end{smallmatrix}\right]\;}
  P_k^{k+1}\oplus P'_0
  \xrightarrow{\;[\partial_k^{k+1},f_0]\;}
  P_k^k\stackrel{\partial_k^k}{\longrightarrow}P_k^{k-1}
  \longrightarrow\cdots.
\]
Thus we have the following chain map
\[
\begin{tikzcd}[column sep=1.5em,row sep=2em]
  \mathbf P_{k+1} \arrow[d,"\pi_{k+1}^\bullet"']
  &[-0.7em] \cdots \arrow[r]
  &[-0.4em] P_k^{k+2}\oplus P'_1
    \arrow[r,"\partial_{k+1}^{k+2}"] \arrow[d,"0"]
  & P_k^{k+1}\oplus P'_0
    \arrow[r,"{[\partial_k^{k+1},f_0]}"]
    \arrow[d,"{[0,p'_0]}"']
  &[0.6em] P_k^k
    \arrow[r,"\partial_k^k"] \arrow[d,"\pi_k^k"]
  & P_k^{k-1}
    \arrow[r,"\partial_k^{k-1}"] \arrow[d,"\pi_k^{k-1}"]
  & P_k^{k-2}
    \arrow[r] \arrow[d,"\pi_k^{k-2}"]
  &[-0.4em] \cdots \\
  \mathbf M_{k+1}
  & \cdots \arrow[r]
  & 0 \arrow[r]
  & M_{k+1} \arrow[r,"d_{k+1}"]
  & M_k \arrow[r,"d_k"]
  & M_{k-1} \arrow[r,"d_{k-1}"]
  & M_{k-2} \arrow[r]
  & \cdots .
\end{tikzcd}
\]
Consider the following commutative diagram
\[
\begin{tikzcd}[
  ampersand replacement=\&,
  column sep=0.65em,
  row sep=2em
]
  \operatorname{Cone}(\pi_k^\bullet)\colon {}
  \&[-0.85em] \cdots \arrow[r]
  \& P_k^{k+2}
     \arrow[r,"-\partial_k^{k+2}"]
     \arrow[d,hook,"{\left[\begin{smallmatrix}1\\0\end{smallmatrix}\right]}"']
  \& P_k^{k+1}
     \arrow[r,"-\partial_k^{k+1}"]
     \arrow[d,hook,"{\left[\begin{smallmatrix}1\\0\end{smallmatrix}\right]}"']
  \& P_k^k
     \arrow[r,"{\left[\begin{smallmatrix}
       \pi_k^k\\-\partial_k^k
     \end{smallmatrix}\right]}"]
     \arrow[d,hook,"{\left[\begin{smallmatrix}0\\1\end{smallmatrix}\right]}"']
  \&[0.9em] M_k\oplus P_k^{k-1}
     \arrow[r] \arrow[d,equal]
  \& \cdots \\
  \operatorname{Cone}(\pi_{k+1}^\bullet)\colon {}
  \& \cdots \arrow[r]
  \& P_k^{k+2}\oplus P'_1
     \arrow[r] \arrow[d,two heads,"{[0\;1]}"']
  \& P_k^{k+1}\oplus P'_0
     \arrow[r] \arrow[d,two heads,"{[0\;1]}"']
  \& M_{k+1}\oplus P_k^k
     \arrow[r,"{\left[\begin{smallmatrix}
       d_{k+1} & \pi_k^k\\
       0       & -\partial_k^k
     \end{smallmatrix}\right]}"{yshift=1ex}]
     \arrow[d,two heads,"{[1\;0]}"']
  \& M_k\oplus P_k^{k-1}
     \arrow[r] \arrow[d,"0"]
  \& \cdots \\
  {}
  \& \cdots \arrow[r]
  \& P'_1 \arrow[r,"p'_1"]
  \& P'_0 \arrow[r,"p'_0"]
  \& M_{k+1} \arrow[r]
  \& 0
 \arrow[r] \&\cdots
\end{tikzcd}
\]
Note that the first and third rows are both $\C(\Pp,-)$-exact
and $\C(-,\Pp)$-exact, it follows from the long exact homology
sequence that the middle row is also $\C(\Pp,-)$-exact
and $\C(-,\Pp)$-exact.

Since $\pi_i^\bullet$ is a chain map and
$\pi_i^{i-1}=\pi_{i-1}^{i-1}$ for $i\geq 1$, we have
\[
  d_i\pi_i^i
  =\pi_i^{i-1}\partial_i^i
  =\pi_{i-1}^{i-1}\partial_i^i.
\]
Thus we have the following chain map $\pi^\bullet$:
\[
\begin{tikzcd}[column sep=2em, row sep=2em]
  \cdots \arrow[r]
  & P_2^2 \arrow[r,"\partial_2^2"] \arrow[d,"\pi_2^2"']
  & P_1^1 \arrow[r,"\partial_1^1"] \arrow[d,"\pi_1^1"']
  & P_0^0 \arrow[r] \arrow[d,"\pi_0^0"']
  & 0 \arrow[d,equal] \\
  \cdots \arrow[r]
  & M_2 \arrow[r,"d_2"]
  & M_1 \arrow[r,"d_1"]
  & M_0 \arrow[r]
  & 0 .
\end{tikzcd}
\]
Its mapping cone is the complex
\[
  \operatorname{Cone}(\pi^\bullet)\colon
  \cdots\longrightarrow M_2\oplus P_1^1
  \xrightarrow{\;\left[\begin{smallmatrix}
    d_2 & \pi_1^1\\ 0 & -\partial_1^1
  \end{smallmatrix}\right]\;}
  M_1\oplus P_0^0
  \xrightarrow{\;[d_1\;\pi_0^0]\;}
  M_0\longrightarrow 0.
\]
By construction, for any $i\geq 0$, the three terms in degrees
$i+1,i,i-1$ and the morphisms between them are the same as those
in $\operatorname{Cone}(\pi_{i+1}^\bullet)$.
Since $\operatorname{Cone}(\pi_{i+1}^\bullet)$ is both
$\C(\Pp,-)$-exact and $\C(-,\Pp)$-exact for any $i\geq 0$,
so is $\operatorname{Cone}(\pi^\bullet)$. 

Note that  we have  the following
commutative diagram with split exact columns
\[
\begin{tikzcd}[
  ampersand replacement=\&,
  column sep=3.8em, row sep=2.5em
]
  \cdots \arrow[r]
  \&[-1.5em] M_2 \arrow[r,"d_2"]
    \arrow[d,hook,"{\left[\begin{smallmatrix}1\\0\end{smallmatrix}\right]}"']
  \& M_1 \arrow[r,"d_1"]
    \arrow[d,hook,"{\left[\begin{smallmatrix}1\\0\end{smallmatrix}\right]}"']
  \& M_0 \arrow[r,"d_0"]
    \arrow[d,hook,"{\left[\begin{smallmatrix}1\\d_0\end{smallmatrix}\right]}"']
  \& M \arrow[r] \arrow[d,equal]
  \&[-1.7em] 0 \\
  \cdots \arrow[r]
  \& M_2\oplus P_1^1
    \arrow[r,"{\left[\begin{smallmatrix}
      d_2 & \pi_1^1\\ 0 & -\partial_1^1
    \end{smallmatrix}\right]}"]
    \arrow[d,two heads,"{[0\;1]}"']
  \& M_1\oplus P_0^0
    \arrow[r,"{\left[\begin{smallmatrix}
      d_1 & \pi_0^0\\ 0 & 0
    \end{smallmatrix}\right]}"]
    \arrow[d,two heads,"{[0\;1]}"']
  \& M_0\oplus M
    \arrow[r,"{[0\;1]}"]
    \arrow[d,two heads,"{[-d_0\;1]}"']
  \& M \arrow[r] \arrow[d]
  \& 0 \\
  \cdots \arrow[r,"-\partial_2^2"]
  \& P_1^1 \arrow[r,"-\partial_1^1"]
  \& P_0^0 \arrow[r,"-d_0\pi_0^0"]
  \& M \arrow[r]
  \& 0 \arrow[r]
  \& 0 .
\end{tikzcd}
\]
The middle row is isomorphic to the direct sum of
$\operatorname{Cone}(\pi^\bullet)$ and the split exact complex $0\longrightarrow M\stackrel{1}{\longrightarrow}M\longrightarrow 0$.
Since the first and second rows are both $\C(\Pp,-)$-exact
and $\C(-,\Pp)$-exact, it follows
from the long exact homology sequence that the third row is also
$\C(\Pp,-)$-exact and $\C(-,\Pp)$-exact.
Hence $M$ has a $\C(-,\Pp)$-exact $\Pp$-resolution.
\end{proof}

Similarly, we have the following result for $\Pp$-coresolutions.

\begin{lemma}\label{int:coresolution-replacement}
Let $M$ be an object in $\C$. Assume that there is a complex
\[
  0\longrightarrow M
  \stackrel{d_0}{\longrightarrow}M_0
  \stackrel{d_1}{\longrightarrow}M_1
  \stackrel{d_2}{\longrightarrow}M_2
  \longrightarrow\cdots
\]
which is both $\C(\Pp,-)$-exact and $\C(-,\Pp)$-exact.
If $M_i$ has a $\C(\Pp,-)$-exact $\Pp$-coresolution for any
$i\geq 0$, then $M$ has a $\C(\Pp,-)$-exact $\Pp$-coresolution.
\end{lemma}

\begin{proposition}\label{int:gp-first-two}
Let $A\stackrel{x}\longrightarrow B\longrightarrow
G_1\longrightarrow\cdots\longrightarrow G_n$
be an $n$-exact sequence in $\C$ with all $G_i\in\G$.
Then $A\in\G$ if and only if $B\in\G$.
\end{proposition}

\begin{proof}
If $B\in\G$, then there exists a $\C(\Pp,-)$-exact
$\Pp$-coresolution of $B$. Similarly, there exists a
$\C(\Pp,-)$-exact $\Pp$-coresolution of $G_i$ for any
$1\leq i\leq n$. It follows from Lemma~\ref{pre:n-exact-criterion}
and Lemma~\ref{intr:gp-hom-exact} that the $n$-exact sequence
\[
  A\stackrel{x}{\longrightarrow}B{\longrightarrow}G_1
  \longrightarrow\cdots\longrightarrow G_n
\]
is both $\C(\Pp,-)$-exact and $\C(-,\Pp)$-exact.
Hence there exists a $\C(\Pp,-)$-exact $\Pp$-coresolution
\[
  0\longrightarrow A\longrightarrow P_{-1}
  \longrightarrow P_{-2}\longrightarrow\cdots
\]
by Lemma~\ref{int:coresolution-replacement}.
It follows from Proposition~\ref{int:automatic-gaps} that the
above complex is $\C(-,\Pp)$-$n$-exact.

Let $P$ be any object in $\Pp$.
Since $B,G_n\in\G$, we have 
$\En^i(B,P)=\En^i(G_n,P)=0$ for any $i\geq 1$ by Lemma \ref{intr:gp-hom-exact}.
It follows from Lemma~\ref{intr:balanced} that the sequence
of abelian groups
\[
  0=\En^i(B,P)\longrightarrow\En^i(A,P)
  \longrightarrow\En^{i+1}(G_n,P)=0
\]
is exact. Hence $\En^i(A,P)=0$ for any $i\geq 1$.
Since $\C$ has enough projective $n$-blocks, there exist
$n$-exact sequences
\[
  K_{i+1}\stackrel{f_{i+1}}{\longrightarrow}P_{in+n-1}
  \longrightarrow\cdots\longrightarrow P_{in}
  \longrightarrow K_i
\]
with $K_0=A$ and $P_j\in\Pp$ for any $i,j\geq 0$.
By dimension shifting, we have
\[
  \En^1(K_i,P)\cong\En^2(K_{i-1},P)
  \cong\cdots\cong\En^{i+1}(A,P)=0
\]
for any $i\geq 1$. Note that the sequence of abelian groups
\[
  \C(P_{in+n-1},P)
  \stackrel{\C(f_{i+1},P)}{\longrightarrow}
  \C(K_{i+1},P)\longrightarrow\En^1(K_i,P)=0
\]
is exact. Hence
$\C(f_{i+1},P)$ is epic, which implies that the above
$n$-exact sequences are $\C(-,\Pp)$-exact.
So we get a $\C(-,\Pp)$-$n$-exact complex
\[
  \cdots\longrightarrow P_2\longrightarrow P_1
  \longrightarrow P_0\longrightarrow A\longrightarrow 0.
\]
Hence there is a complete projective $n$-resolution
\[
  \cdots\longrightarrow P_1\longrightarrow P_0
  \longrightarrow P_{-1}\longrightarrow P_{-2}
  \longrightarrow\cdots
\]
by pasting these two complexes together, which implies that
$A\in\G$.

Conversely, assume that $A\in\G$. Take a $\C(-,\Pp)$-exact
projective $n$-block
\[
  A\stackrel{f}{\longrightarrow}P_0\longrightarrow\cdots
  \longrightarrow P_{n-1}\longrightarrow A'
\]
with $A'\in\G$.
By Lemma~\ref{intr:gp-hom-exact}, there exists a morphism
$t\colon B\to P_0$ such that $tx=f$. By the $n$-cokernel
property, there exist morphisms $t_i\colon G_i\to P_i$
$(1\leq i<n)$ and $t_n\colon G_n\to A'$ which make the
following diagram commutative
\[
\xymatrix{
  A\ar[r]^x\ar@{=}[d]
  & B\ar[r]\ar[d]_{t}
  & G_1\ar[r]\ar[d]^{t_1}
  & \cdots\ar[r]
  & G_{n-1}\ar[r]\ar[d]^{t_{n-1}}
  & G_n\ar[d]^{t_n}\\
  A\ar[r]^f
  & P_0\ar[r]
  & P_1\ar[r]
  & \cdots\ar[r]
  & P_{n-1}\ar[r]
  & A'.
}
\]
By Proposition~\ref{pre:n-pushout-pullback}\textup{(2)}, the last
$n$ squares form an $n$-pullback. Thus we have an $n$-exact sequence
\[
  B\longrightarrow G_1\oplus P_0\longrightarrow\cdots
  \longrightarrow G_n\oplus P_{n-1}\longrightarrow A'.
\]
Since $G_i\in\G$ and $P_{i-1}\in\Pp$, we have
$G_i\oplus P_{i-1}\in\G$ for any $1\leq i\leq n$. Since $A'\in\G$, we can conclude
that $B\in\G$ by the above proof, as desired.
\end{proof}

\begin{theorem}\label{int:gp-direct-summands}
$\G$ is closed under direct summands.
\end{theorem}

\begin{proof}
Assume that $G\in\G$ and $M$ is a direct summand of $G$.
Then there exists an object $N$ in $\C$ such that
$G=M\oplus N$. Consider the following complex
\[
  0\longrightarrow M
  \xrightarrow{\left[\begin{smallmatrix}1\\0\end{smallmatrix}\right]}
  G
  \xrightarrow{\left[\begin{smallmatrix}0&0\\0&1\end{smallmatrix}\right]}
  G
  \xrightarrow{\left[\begin{smallmatrix}1&0\\0&0\end{smallmatrix}\right]}
  G
  \xrightarrow{\left[\begin{smallmatrix}0&0\\0&1\end{smallmatrix}\right]}
  G\longrightarrow\cdots.
\]
It is easy to check that the above complex is both
$\C(\Pp,-)$-exact and $\C(-,\Pp)$-exact.
Since $G\in\G$, there exists a $\C(\Pp,-)$-exact
$\Pp$-coresolution of $G$. It follows from
Lemma~\ref{int:coresolution-replacement} that there exists
a $\C(\Pp,-)$-exact $\Pp$-coresolution
\[
  0\longrightarrow M\longrightarrow P_{-1}
  \longrightarrow P_{-2}\longrightarrow\cdots.
\]
By Proposition~\ref{int:automatic-gaps}, the above complex
is $\C(-,\Pp)$-$n$-exact.

On the other hand, it follows from
Lemma~\ref{intr:gp-hom-exact}(1) that
$\En^i(M,P)=0$ for any $P\in\Pp$ and $i\geq 1$.
Following an argument similar to the proof of
Proposition~\ref{int:gp-first-two}, one can show that
there exists a $\C(-,\Pp)$-$n$-exact complex
\[
  \cdots\longrightarrow P_2\longrightarrow P_1
  \longrightarrow P_0\longrightarrow M\longrightarrow 0
\]
with $P_i\in\Pp$ for any $i\geq 0$.
Hence $M\in\G$, as desired.
\end{proof}

Next we consider the stability of Gorenstein projective
objects. We first give the following characterization of
Gorenstein projective objects.

\begin{theorem}\label{int:stability}
Let $M$ be an object in $\C$. Then the following statements
are equivalent.

(1) $M$ is Gorenstein projective.

(2) There exist $\C(-,\G)$-exact and $\C(\G,-)$-exact
$n$-exact sequences
\[
  K_{i+1}\longrightarrow G_{in+n-1}
  \longrightarrow\cdots\longrightarrow G_{in}
  \longrightarrow K_i,
  \quad i\in\mathbb Z,
\]
with $G_j\in\G$ for any $j\in\mathbb Z$ and $K_0=M$.

(3) There exist $\C(-,\Pp)$-exact $n$-exact sequences
\[
  K_{i+1}\longrightarrow G_{in+n-1}
  \longrightarrow\cdots\longrightarrow G_{in}
  \longrightarrow K_i,
  \quad i\in\mathbb Z,
\]
with $G_j\in\G$ for any $j\in\mathbb Z$ and $K_0=M$.
\end{theorem}

\begin{proof}
$(1)\Rightarrow(2)$ Let $M$ be a Gorenstein projective
object in $\C$. Consider the following $n$-exact sequences
\[
  0\longrightarrow\cdots\longrightarrow 0
  \longrightarrow M\stackrel{1}{\longrightarrow}M\;\text{
and}\;
  M\stackrel{1}{\longrightarrow}M
  \longrightarrow 0\longrightarrow\cdots\longrightarrow 0
\]
which are both $\C(-,\G)$-exact and $\C(\G,-)$-exact.
Hence (2) follows.

$(2)\Rightarrow(3)$ It is clear since $\Pp\subseteq\G$.

$(3)\Rightarrow(1)$ It follows from
Lemma~\ref{pre:n-exact-criterion} that the complexes
\[
  \cdots\longrightarrow G_1\longrightarrow G_0
  \longrightarrow M\longrightarrow 0\;\text{and}\;
  0\longrightarrow M\longrightarrow G_{-1}
  \longrightarrow G_{-2}\longrightarrow\cdots
\]
are both $\C(\Pp,-)$-exact and $\C(-,\Pp)$-exact.
Since $G_i\in\G$, it follows from
Lemma~\ref{int:resolution-replacement} and Lemma~
\ref{int:coresolution-replacement} that there exist
a $\C(-,\Pp)$-exact $\Pp$-resolution
\[
  \mathbf P\colon\cdots\longrightarrow P_1
  \longrightarrow P_0\longrightarrow M\longrightarrow 0
\]
and a $\C(\Pp,-)$-exact $\Pp$-coresolution
\[
  0\longrightarrow M\longrightarrow P_{-1}
  \longrightarrow P_{-2}\longrightarrow\cdots.
\]
By Proposition~\ref{int:automatic-gaps}, the latter is
$\C(-,\Pp)$-$n$-exact.

Let $\mathbf Q\to M$ be a projective $n$-resolution of $M$.
Note that $\mathbf Q\to M$ is also a $\Pp$-resolution of
$M$ by Lemma~\ref{pre:n-exact-criterion}. Hence
$\mathbf P$ and $\mathbf Q$ are homotopy equivalent
by the usual comparison argument. For any $P\in\Pp$
and $i\geq 1$, we have
\[
  \En^i(M,P)=H^{in}\bigl(\C(\mathbf Q,P)\bigr)
  \cong H^{in}\bigl(\C(\mathbf P,P)\bigr)=0.
\]
Following an argument similar to the proof of
Proposition~\ref{int:gp-first-two}, one can show that
$\mathbf Q\to M$ is $\C(-,\Pp)$-$n$-exact.
Hence $M\in\G$, as desired.
\end{proof}

Set $\G^1=\G$. Inductively, we define the following
subcategories of $\C$ for any integer $m\geq 1$.
Let $\G^{m+1}$ be the full subcategory of $\C$ consisting
of all objects $M$ for which there exist
$\C(-,\G^m)$-exact and $\C(\G^m,-)$-exact
$n$-exact sequences
\[
  K_{i+1}\longrightarrow G_{in+n-1}
  \longrightarrow\cdots\longrightarrow G_{in}
  \longrightarrow K_i,
  \quad i\in\mathbb Z,
\]
with $G_j\in\G^m$ for any $j\in\mathbb Z$ and $K_0=M$.

Dually, we can define the subcategories
$\mathcal{GI}^m$ of $\C$ for any integer $m\geq 1$.

\begin{corollary}\label{int:iteration}
For any integer $m\geq 1$, $\G^m=\G$ and
$\mathcal{GI}^m=\mathcal{GI}$.
\end{corollary}

\begin{proof}
We only prove the first equality. The proof of the second
one is similar. By Theorem~\ref{int:stability}
$(1)\Leftrightarrow(2)$, we have $\G^2=\G$.
The assertion follows by induction on $m$.
\end{proof}

\section{Gorenstein projective dimension and approximations}
\label{sec:approximations}

For any object $M$ in $\C$, we denote by $\pd M$
and $\operatorname{id} M$ the projective dimension and
the injective dimension of $M$, respectively, in the
sense of \cite[Definition~4.9]{Luo}. 

Let $M$ be an object in $\C$. Consider a projective
$n$-resolution of $M$
\[
  \cdots\longrightarrow P_2\longrightarrow P_1
  \longrightarrow P_0\longrightarrow M\longrightarrow 0
\]
where $K_0=M$ and $i\geq 0$.
For any integer $m\geq 0$, we call $K_m$ an
\emph{$m$th $n$-syzygy} of $M$. We denote 
by $\Omega_n^m M$.
When $m=1$, we simply write $\Omega_n M$.

\begin{definition}\label{int:gorenstein-dimension}
Let $M$ be an object in $\C$. The \emph{Gorenstein
projective dimension} of $M$, denoted by $\Gpd M$,
is the smallest nonnegative integer $m$ such that
$\Omega_n^m M\in\G$ for some projective $n$-resolution
of $M$. If no such integer exists, we set
$\Gpd M=\infty$. Dually, we define the \emph{Gorenstein injective
dimension} of $M$, denoted by $\Gid M$.
\end{definition}

We denote by $\widehat{\G}$ (respectively
$\widehat{\mathcal{GI}}$) the full subcategory of $\C$
consisting of all objects of finite Gorenstein projective
(respectively Gorenstein injective) dimension.

\begin{proposition}\label{int:gpd-syzygy}
Let $M$ be an object in $\C$ and let $m\geq 0$ be an
integer. Then the following statements are equivalent.

(1) $\Gpd M\leq m$.

(2) There exists an $m$th $n$-syzygy of $M$ which
is Gorenstein projective.

(3) Any $m$th $n$-syzygy of $M$ is Gorenstein
projective.
\end{proposition}
\begin{proof}
$(1)\Rightarrow(2)$ and $(3)\Rightarrow(1)$ follow
directly from the definitions.

$(2)\Rightarrow(3)$ We proceed by induction on $m$.
The assertion is clear for $m=0$. Assume that $m\geq 1$.
Let $K_m$ and $K'_m$ be two $m$th $n$-syzygies of $M$
with $K'_m\in\G$. Consider the following $n$-exact
sequences
\[
  K_1\longrightarrow P_{n-1}\longrightarrow\cdots
  \longrightarrow P_0\longrightarrow M\;\text{and}\;
  K'_1\longrightarrow P'_{n-1}\longrightarrow\cdots
  \longrightarrow P'_0\longrightarrow M
\]
in the corresponding projective $n$-resolutions of $M$.
Since all $P_i$ are projective, we have the following
commutative diagram
\[
\xymatrix@C=2em@R=1.8em{
  K_1 \ar[r] \ar[d]
  & P_{n-1} \ar[r] \ar[d]
  & \cdots \ar[r]
  & P_0 \ar[r] \ar[d]
  & M \ar@{=}[d] \\
  K'_1 \ar[r]
  & P'_{n-1} \ar[r]
  & \cdots \ar[r]
  & P'_0 \ar[r]
  & M.
}
\]
By Proposition~\ref{pre:n-pushout-pullback}(1),
we get an $n$-exact sequence
\[
  K_1\stackrel{f}{\longrightarrow}P_{n-1}\oplus K'_1
  \longrightarrow P_{n-2}\oplus P'_{n-1}
  \longrightarrow\cdots
  \longrightarrow P_0\oplus P'_1
  \longrightarrow P'_0.
\]
Since $P'_0$ is projective, it follows from
Lemma~\ref{intr:balanced} that the sequence
\[
  \C(P_{n-1}\oplus K'_1,K_1)
  \stackrel{\C(f,K_1)}{\longrightarrow}
  \C(K_1,K_1)\longrightarrow\En^1(P'_0,K_1)=0
\]
is exact. Hence $f$ is a section. Thus there exists
an object $X\in\C$ such that $K_1\oplus X\cong P_{n-1}\oplus K'_1$.

If $m=1$, then $K'_1\in\G$. It follows from
Theorem~\ref{int:gp-direct-summands} that $K_1\in\G$. Assume that the assertion holds for $m-1$, where
$m\geq 2$. Since $\C$ has enough projective
$n$-blocks, there exists a projective $n$-resolution
\[
  \cdots\longrightarrow Q_2\longrightarrow Q_1
  \longrightarrow Q_0\longrightarrow X\longrightarrow 0
\]
of $X$. Let $L_{m-1}$ be the corresponding $(m-1)$st
$n$-syzygy of $X$. From the direct sum of the
projective $n$-resolutions of $K_1$ and $X$,
we get the following complex
\[
  0\longrightarrow K_m\oplus L_{m-1}
  \longrightarrow P_{mn-1}\oplus Q_{(m-1)n-1}
  \longrightarrow\cdots
  \longrightarrow P_n\oplus Q_0
  \longrightarrow K_1\oplus X
  \longrightarrow 0,
\]
which is obtained by splicing $m-1$ projective
$n$-blocks. Hence $K_m\oplus L_{m-1}$ is an
$(m-1)$st $n$-syzygy of $K_1\oplus X$.

On the other hand, since $P_{n-1}\in\Pp$, there
exists a projective $n$-resolution
\[
  \cdots\longrightarrow 0\longrightarrow 0\longrightarrow P_{n-1}
  \stackrel{1}{\longrightarrow}
  P_{n-1}\longrightarrow 0.
\]
It follows from the direct sum of the above projective
$n$-resolution and the projective $n$-resolution of
$K'_1$ that there exists a complex
\[
  0\longrightarrow K'_m
  \longrightarrow P'_{mn-1}
  \longrightarrow\cdots
  \longrightarrow P'_{n+1}
  \longrightarrow P_{n-1}\oplus P'_n
  \longrightarrow P_{n-1}\oplus K'_1
  \longrightarrow 0,
\]
which is obtained by splicing $m-1$ projective
$n$-blocks. Hence $K'_m$ is an $(m-1)$st
$n$-syzygy of $P_{n-1}\oplus K'_1$. Since $K_1\oplus X\cong P_{n-1}\oplus K'_1$ and
$K'_m\in\G$, we have $K_m\oplus L_{m-1}\in\G$
by the induction hypothesis. Hence $K_m\in\G$ by
Theorem~\ref{int:gp-direct-summands}, as desired.
\end{proof}

\begin{lemma}\label{int:gp-comparison}
Let $G$ be a Gorenstein projective object in $\C$.
Consider the following diagram with $n$-exact rows
\[
\xymatrix{
  \mathbf A\colon
  & A \ar[r]^{a} \ar@{-->}[d]_{g}
  & A_{n-1} \ar[r] \ar@{-->}[d]^{v_{n-1}}
  & \cdots \ar[r]
  & A_0 \ar[r]^{b} \ar@{-->}[d]^{v_0}
  & G \ar@{-->}[d]^{f} \\
  \mathbf P\colon
  & K_1 \ar[r]^{x}
  & P_{n-1} \ar[r]
  & \cdots \ar[r]
  & P_0 \ar[r]^{y}
  & M
}
\]
where $P_i\in\Pp$ for any $0\leq i\leq n-1$.
Then the following hold.

(1) Any morphism $g:A\to K_1$ extends to a chain
map $\mathbf A\to\mathbf P$.

(2) If $A_i\in\Pp$ for any $0\leq i\leq n-1$,
then $A\in\G$ and any morphism $f:G\to M$ lifts
to a chain map $\mathbf A\to\mathbf P$.
\end{lemma}

\begin{proof}
(1) By Lemma~\ref{intr:gp-hom-exact}(2),
$\mathbf A$ is $\C(-,\Pp)$-exact.
Since $P_{n-1}\in\Pp$, there exists a morphism
$v_{n-1}:A_{n-1}\to P_{n-1}$ such that
$v_{n-1}a=xg$.
The assertion follows from the $n$-cokernel
property of $\mathbf A$.

(2) Since $G\in\G$, it follows from
Proposition~\ref{int:gpd-syzygy} that $A\in\G$.
Since $A_0$ is projective, there exists a morphism
$v_0:A_0\to P_0$ such that $yv_0=fb$.
The assertion follows from the $n$-kernel property
of $\mathbf P$.
\end{proof}

\begin{theorem}\label{int:gpd-vanishing}
Let $M$ be an object in $\C$ with $\Gpd M<\infty$
and let $m\geq 0$ be an integer. Then $\Gpd M\leq m$
if and only if $\En^i(M,P)=0$ for any $P\in\Pp$
and any integer $i>m$.
\end{theorem}

\begin{proof}
Let $K_j$ be the $j$th $n$-syzygy of $M$ in a
projective $n$-resolution of $M$, where $K_0=M$.
It follows from Lemma~\ref{intr:balanced} that $\En^i(K_j,P)\cong\En^{i+j}(M,P)$
for any $P\in\Pp$, $i\geq 1$ and $j\geq 0$.

Assume that $\Gpd M\leq m$. By
Proposition~\ref{int:gpd-syzygy}, we have $K_m\in\G$.
Hence
\[
  \En^{m+i}(M,P)\cong\En^i(K_m,P)=0
\]
for any $P\in\Pp$ and $i\geq 1$.

Conversely, assume that $\En^i(M,P)=0$ for any
$P\in\Pp$ and $i>m$. Let $\Gpd M=s$.
Suppose that $s>m$. By Proposition~\ref{int:gpd-syzygy},
we have $K_s\in\G$ and $K_{s-1}\notin\G$.
By Lemma~\ref{int:gp-comparison}(1), we have
the following commutative diagram
\[
\xymatrix{
  K_s \ar[r] \ar@{=}[d]
  & Q_{n-1} \ar[r] \ar[d]
  & \cdots \ar[r]
  & Q_0 \ar[r] \ar[d]
  & G \ar[d] \\
  K_s \ar[r]
  & P_{sn-1} \ar[r]
  & \cdots \ar[r]
  & P_{(s-1)n} \ar[r]
  & K_{s-1},
}
\]
where both rows are projective $n$-blocks and $G\in\G$. It follows from
Proposition~\ref{pre:n-pushout-pullback}(2) that
we have an $n$-exact sequence
\[
  Q_{n-1}\longrightarrow Q_{n-2}\oplus P_{sn-1}\longrightarrow\cdots
  \longrightarrow G\oplus P_{(s-1)n}
  \stackrel{f}{\longrightarrow}K_{s-1}.
\]
Note that $\En^1(K_{s-1},Q_{n-1})
  \cong\En^s(M,Q_{n-1})=0$.
By Lemma~\ref{intr:balanced}, we have an exact
sequence
\[
  \C(K_{s-1},G\oplus P_{(s-1)n})
  \stackrel{\C(K_{s-1},f)}{\longrightarrow}
  \C(K_{s-1},K_{s-1})
  \longrightarrow\En^1(K_{s-1},Q_{n-1})=0.
\]
Hence $f$ is a retraction. Thus $K_{s-1}$ is a
direct summand of $G\oplus P_{(s-1)n}$ and
$K_{s-1}\in\G$, a contradiction.
Hence $\Gpd M\leq m$.
\end{proof}

\begin{definition}\label{int:approximation}
Let $\mathcal X$ be a full subcategory of $\C$ and let
$M$ be an object in $\C$.

(1) A morphism $f:X\to M$ with $X\in\mathcal X$
is called a \emph{right $\mathcal X$-approximation}
 of $M$ if the sequence
\[
  \C(X',X)\stackrel{\C(X',f)}{\longrightarrow}
  \C(X',M)\longrightarrow 0
\]
is exact for any $X'\in\mathcal X$.

(2) A morphism $g:M\to X$ with $X\in\mathcal X$
is called a \emph{left $\mathcal X$-approximation}
 of $M$ if the sequence
\[
  \C(X,X')\stackrel{\C(g,X')}{\longrightarrow}
  \C(M,X')\longrightarrow 0
\]
is exact for any $X'\in\mathcal X$.
\end{definition}

\begin{theorem}\label{int:gp-approximation}
Let $M$ be an object in $\widehat{\G}$.
Then there exists an epimorphism $f:G_M\to M$ with
$G_M\in\G$ such that the following hold.

(1) $f$ is a right $\G$-approximation of $M$.

(2) Let $g:G\to G_M$
be a morphism in $\C$ with $G\in\G$. If $fg$ factors through a
projective object, then so does $g$.

(3) If $\Gpd M=m\geq 1$, then there exists a commutative diagram
\[
\xymatrix@C=2em@R=2em{
  K_m \ar[r] \ar@{=}[d]
  & Q'_{mn-1} \ar[r] \ar[d]
  & \cdots \ar[r]
  & Q'_0 \ar[r] \ar[d]
  & G_M \ar[d]^{f} \\
  K_m \ar[r]
  & P_{mn-1} \ar[r]
  & \cdots \ar[r]
  & P_0 \ar[r]
  & M,
}
\]
where both rows are obtained by splicing $m$ projective
$n$-blocks.
\end{theorem}

\begin{proof}
Let $m=\Gpd M$. If $m=0$, then $M\in\G$ and the
assertion follows by taking $f=1_M$. In the following,
we assume that $m\geq 1$.

(1) Let $K_i$ be the $i$th $n$-syzygy of $M$ in a
projective $n$-resolution of $M$, where $K_0=M$.
It follows from Proposition~\ref{int:gpd-syzygy}
that $K_m\in\G$. Let $G_m=K_m$ and $u_m=1_{K_m}$.
By
Lemma~\ref{int:gp-comparison}(1), we have the following commutative diagram
\[
\xymatrix{
  G_{i+1} \ar[r]^{a_i} \ar[d]_{u_{i+1}}
  & Q'_{in+n-1} \ar[r] \ar[d]^{v_{in+n-1}}
  & \cdots \ar[r]
  & Q'_{in} \ar[r]^{b_i} \ar[d]^{v_{in}}
  & G_i \ar[d]^{u_i} \\
  K_{i+1} \ar[r]^{x_i}
  & P_{in+n-1} \ar[r]
  & \cdots \ar[r]
  & P_{in} \ar[r]^{y_i}
  & K_i,
}
\]
where both rows are projective $n$-blocks and $G_i\in\G$ for any $m-1\geq i\geq 0$.

For $i=0$, consider the following split $n$-exact sequence
\[
  0\longrightarrow 0\longrightarrow\cdots
  \longrightarrow P_0
  \stackrel{1}{\longrightarrow}P_0.
\]
It follows from the direct sum of the first row of
the above commutative diagram and the split $n$-exact
sequence that we have the following commutative diagram
with $n$-exact rows
\[
\xymatrix{
  G_1 \ar[r] \ar[d]_{u_1}
  & Q'_{n-1} \ar[r] \ar[d]^{v_{n-1}}
  & \cdots \ar[r]
  & Q'_0\oplus P_0
    \ar[r]^{\left[\begin{smallmatrix}
    b_0&0\\
    0&1
  \end{smallmatrix}\right]}
    \ar[d]_{[v_0\; 1]}
  & G_0\oplus P_0 \ar[d]^{[u_0\; y_0]} \\
  K_1 \ar[r]
  & P_{n-1} \ar[r]
  & \cdots \ar[r]
  & P_0 \ar[r]^{y_0}
  & M
}
\]
where $[v_0\; 1]$ is a retraction with right inverse
$\left[\begin{smallmatrix}0\\1\end{smallmatrix}\right]$.
For simplicity, we still denote $Q'_0\oplus P_0$ and
$G_0\oplus P_0$ by $Q'_0$ and $G_0$, respectively,
and the corresponding morphisms by $b_0$, $v_0$ and $u_0$.
Let $G_M=G_0$ and $f=u_0$. Then $G_M\in\G$.
Since $v_0$ is a retraction and $y_0$ is epic,
$fb_0=y_0v_0$ is epic. Hence $f$ is epic.

Let $G$ be an object in $\G$. By
Lemma~\ref{intr:gp-hom-exact}(1), we have
$\En^j(G,P)=0$ for any $P\in\Pp$ and $j\geq 1$.
We claim that $\En^1(G,u_1)$ is an isomorphism.
If $m=1$, then the assertion follows from $u_1=1_{K_1}$.
Assume that $m\geq 2$. For $1\leq i<m$, applying
the functor $\C(G,-)$ to the $n$-exact sequence
\[
  K_{i+1}\longrightarrow P_{in+n-1}
  \longrightarrow\cdots\longrightarrow P_{in}
  \longrightarrow K_i,
\]
we have an exact sequence
\[
  0=\En^i(G,P_{in})
  \longrightarrow\En^i(G,K_i)
  \longrightarrow\En^{i+1}(G,K_{i+1})
  \longrightarrow\En^{i+1}(G,P_{in+n-1})=0
\]
by Lemma~\ref{intr:balanced}.
Hence $\En^i(G,K_i)\cong\En^{i+1}(G,K_{i+1})$.
It follows by dimension shifting that $\En^1(G,K_1)\cong\En^m(G,K_m)$.
Similarly, we have $\En^1(G,G_1)\cong\En^m(G,G_m)$.  Since $G_m=K_m$ and $u_m=1_{K_m}$, we have the
following commutative diagram
\[
\xymatrix{
  \En^1(G,G_1)
    \ar[r]^{\cong} \ar[d]_{\En^1(G,u_1)}
  & \En^m(G,K_m) \ar@{=}[d] \\
  \En^1(G,K_1)
    \ar[r]^{\cong}
  & \En^m(G,K_m)
}
\]
by the naturality of the connecting morphisms.
Hence $\En^1(G,u_1)$ is an isomorphism.

For $i=0$, it follows from Lemma~\ref{intr:balanced}
that we have the following commutative diagram
with exact rows
\[
\xymatrix{
  \C(G,Q'_0)
    \ar[r]^{\C(G,b_0)} \ar[d]_{\C(G,v_0)}
  & \C(G,G_M)
    \ar[r]^{\delta'} \ar[d]^{\C(G,f)}
  & \En^1(G,G_1)
    \ar[r] \ar[d]^{\En^1(G,u_1)}
  & 0 \\
  \C(G,P_0)
    \ar[r]^{\C(G,y_0)}
  & \C(G,M)
    \ar[r]^{\delta}
  & \En^1(G,K_1)
    \ar[r]
  & 0.
}
\]
Since $v_0$ is a retraction, $\C(G,v_0)$ is epic.
It follows from
the Four Lemma that $\C(G,f)$ is epic.
Hence $f$ is a right $\G$-approximation of $M$.

(2) Let $G\in\G$ and let $g:G\to G_M$ be a morphism
such that $fg$ factors through a projective object $P$.
Then there exist morphisms $a:G\to P$ and $b:P\to M$
such that $fg=ba$. Since $P$ is projective and
$y_0$ is epic, there exists a morphism $c:P\to P_0$
such that $y_0c=b$. Hence $fg=y_0ca$ and
$\delta(fg)=0$. So we have 
\[
  \En^1(G,u_1)\delta'(g)=\delta(fg)=0.
\]
Since $\En^1(G,u_1)$ is an isomorphism, we have
$\delta'(g)=0$. Therefore,
$g$ factors through $b_0$ and hence through the
projective object $Q'_0$.

(3) Splicing the $m$ commutative diagrams of projective
$n$-blocks in (1), we get the desired commutative
diagram since $u_m=1_{K_m}$ and $u_0=f$.
\end{proof}

\begin{proposition}\label{int:finite-pd}
Let $M$ be an object in $\widehat{\G}$. Then the
following statements are equivalent.

(1) $\pd M<\infty$.

(2) $\En^1(G,M)=0$ for any $G\in\G$.

(3) $M$ admits a right $\G$-approximation
$P\to M$ with $P\in\Pp$.

Moreover, if one of the above conditions holds,
then $\pd M=\Gpd M$.
\end{proposition}

\begin{proof}
$(1)\Rightarrow(2)$.
Let $\pd M=m$ and let $K_m$ be an $m$th $n$-syzygy
of $M$. By \cite[Proposition~4.10]{Luo}, we have
$K_m\in\Pp$. For any $G\in\G$, it follows from
Lemma~\ref{intr:balanced} by dimension shifting that
\[
  \En^1(G,M)\cong\En^{m+1}(G,K_m)=0.
\]

$(2)\Rightarrow(3)$.
Since $\C$ has enough projective $n$-blocks,
there exists an $n$-exact sequence
\[
  K_1\longrightarrow P_{n-1}
  \longrightarrow\cdots\longrightarrow P_0
  \stackrel{p}{\longrightarrow}M
\]
with all $P_i\in\Pp$. We show that $p$ is a right
$\G$-approximation of $M$.

Let $G\in\G$ and let $g:G\to M$ be any morphism
in $\C$. Since $G\in\G$, there exists a
$\C(-,\Pp)$-exact $n$-exact sequence
\[
  G\stackrel{a}{\longrightarrow}Q_{n-1}
  \longrightarrow\cdots\longrightarrow Q_0
  \longrightarrow G'
\]
with all $Q_i\in\Pp$ and $G'\in\G$.
By Lemma~\ref{intr:balanced}, we have an exact
sequence
\[
  \C(Q_{n-1},M)
  \stackrel{\C(a,M)}{\longrightarrow}
  \C(G,M)\longrightarrow\En^1(G',M)=0.
\]
Hence there exists a morphism $b:Q_{n-1}\to M$
such that $g=ba$. Since $Q_{n-1}$ is projective
and $p$ is epic, there exists a morphism
$c:Q_{n-1}\to P_0$ such that $b=pc$.
Thus $g=pca$. Hence $p$ is a right
$\G$-approximation of $M$.

$(3)\Rightarrow(1)$.
Let $p:P\to M$ be a right $\G$-approximation
of $M$ with $P\in\Pp$. Let $\Gpd M=m$.
If $m=0$, then $M\in\G$. Hence there exists
a morphism $a:M\to P$ such that $pa=1_M$.
Thus $M$ is a direct summand of $P$ and
$M\in\Pp$.

Now we assume that $m\geq 1$. By
Theorem~\ref{int:gp-approximation}(3), we have
the following commutative diagram
\[
\xymatrix{
  K_m \ar[r] \ar@{=}[d]
  & Q'_{mn-1} \ar[r] \ar[d]
  & \cdots \ar[r]
  & Q'_0 \ar[r] \ar[d]
  & G_M \ar[d]^f \\
  K_m \ar[r]
  & P_{mn-1} \ar[r]
  & \cdots \ar[r]
  & P_0 \ar[r]
  & M,
}
\]
where both rows are obtained by splicing $m$
projective $n$-blocks and $f$ is a right
$\G$-approximation of $M$. Since $G_M\in\G$ and $p$ is a right
$\G$-approximation of $M$, there exists a
morphism $h:G_M\to P$ such that $f=ph$.
Hence $f1_{G_M}$ factors through a projective
object. By Theorem~\ref{int:gp-approximation}(2),
so does $1_{G_M}$. Thus $G_M\in\Pp$.

Note that $K_m$ is an $m$th $n$-syzygy of both
$G_M$ and $M$. Since $G_M$ is projective,
we have $K_m\in\Pp$ by
\cite[Proposition~4.10]{Luo}.
Hence $\pd M\leq m$.
On the other hand, since $\Pp\subseteq\G$,
we have $\Gpd M\leq\pd M$.
Thus $\pd M=\Gpd M<\infty$.
\end{proof}

\begin{lemma}\label{int:approximation-section}
Let $M$ be an object in $\widehat{\G}$ and let
$f:G_M\to M$ be a right $\G$-approximation of $M$.
Consider the following commutative diagram
\[
\xymatrix{
  G_1 \ar[r]^{a} \ar[d]_{u}
  & Q_{n-1} \ar[r] \ar[d]^{v}
  & \cdots \ar[r]
  & Q_0 \ar[r] \ar[d]
  & G_M \ar[d]^f \\
  K_1 \ar[r]
  & P_{n-1} \ar[r]
  & \cdots \ar[r]
  & P_0 \ar[r]
  & M,
}
\]
where both rows are projective $n$-blocks.
Then the following statements are equivalent.

(1) $\En^1(f,N):\En^1(M,N)\to\En^1(G_M,N)$
is epic for any $N\in\C$.

(2) $\En^1(f,G_1):\En^1(M,G_1)\to\En^1(G_M,G_1)$
is epic.

(3) The morphism
$\left[\begin{smallmatrix}-a\\u\end{smallmatrix}\right]
:G_1\to Q_{n-1}\oplus K_1$ is a section.

Moreover, if one of the above conditions holds,
then there exists an object $X\in\C$ with
$\pd X<\infty$ such that
$Q_{n-1}\oplus K_1\cong G_1\oplus X$.
\end{lemma}

\begin{proof}
$(1)\Rightarrow(2)$ is clear.

$(2)\Rightarrow(3)$
It follows from
Lemma~\ref{intr:balanced} that we have the following
commutative diagram with exact rows
\[
\xymatrix{
  \C(P_{n-1},G_1) \ar[r] \ar[d]_{\C(v,G_1)}
  & \C(K_1,G_1) \ar[r]^{\delta} \ar[d]_{\C(u,G_1)}
  & \En^1(M,G_1) \ar[r] \ar[d]^{\En^1(f,G_1)}
  & 0 \\
  \C(Q_{n-1},G_1) \ar[r]^{\C(a,G_1)}
  & \C(G_1,G_1) \ar[r]^{\delta'}
  & \En^1(G_M,G_1) \ar[r]
  & 0.
}
\]
Since both $\delta$ and
$\En^1(f,G_1)$ are epic, there exists a morphism
$b:K_1\to G_1$ such that
\[
  \delta'(1_{G_1})
  =\En^1(f,G_1)\delta(b)
  =\delta'(bu).
\]
Hence we obtain that $bu-1\in\ker\delta'$. Then there exists
a morphism $c:Q_{n-1}\to G_1$ such that
$bu-1=ca$. Hence $[c\; b]\left[\begin{smallmatrix}
    -a\\u
  \end{smallmatrix}\right]=1$.
Thus $\left[\begin{smallmatrix}
    -a\\u
  \end{smallmatrix}\right]$ is a section.

$(3)\Rightarrow(1)$.
Let $N$ be an object in $\C$. Similarly, we have
the following commutative diagram with exact rows
\[
\xymatrix{
  & \C(K_1,N) \ar[r]^{\delta} \ar[d]_{\C(u,N)}
  & \En^1(M,N) \ar[r] \ar[d]^{\En^1(f,N)}
  & 0 \\
  \C(Q_{n-1},N) \ar[r]^{\C(a,N)}
  & \C(G_1,N) \ar[r]^{\delta'}
  & \En^1(G_M,N) \ar[r]
  & 0.
}
\]
Since $\left[\begin{smallmatrix}
    -a\\u
  \end{smallmatrix}\right]$ is a section, there exist
morphisms $c:Q_{n-1}\to G_1$ and $b:K_1\to G_1$
such that $bu-ca=1$.
For any morphism $g:G_1\to N$, we have
$g=gbu-gca$. Since $gc\in\C(Q_{n-1},N)$,
it follows from the exactness of the second row
that $\delta'(gca)=0$. Hence
\[
  \delta'(g)=\delta'(gbu)
  =\En^1(f,N)\delta(gb).
\]
Since $\delta'$ is epic, so is $\En^1(f,N)$.

Now assume that (3) holds. Since $\C$ has split
idempotents, there exists an object $X$ in $\C$
such that we have a split exact sequence
\[
  0\longrightarrow G_1
  \stackrel{\left[\begin{smallmatrix}
    -a\\u
  \end{smallmatrix}\right]}{\longrightarrow}
  Q_{n-1}\oplus K_1
  \longrightarrow X\longrightarrow 0.
\]
Let $G$ be an object in $\G$. Applying the functor
$\En^1(G,-)$ to the above split exact sequence
and noting that $\En^1(G,Q_{n-1})=0$, we get
an exact sequence
\[
  0\longrightarrow\En^1(G,G_1)
  \stackrel{\En^1(G,u)}{\longrightarrow}
  \En^1(G,K_1)
  \longrightarrow\En^1(G,X)
  \longrightarrow 0.
\]
It follows from Lemmas~\ref{intr:balanced}
and~\ref{intr:gp-hom-exact}(1) that we have
the following commutative diagram with exact
rows and exact second column
\[
\xymatrix@C=3em@R=1.8em{
  & 0 \ar[d] & \\
  \C(G,G_M) \ar[r] \ar[d]_{\C(G,f)}
  & \En^1(G,G_1) \ar[r] \ar[d]^{\En^1(G,u)}
  & 0 \\
  \C(G,M) \ar[r]
  & \En^1(G,K_1) \ar[r] \ar[d]
  & 0 \\
  & \En^1(G,X) \ar[d] & \\
  & 0. &
}
\]
Since $f$ is a right $\G$-approximation of $M$,
$\C(G,f)$ is epic. Hence $\En^1(G,u)$ is epic.
Thus $\En^1(G,X)=0$.

Let $\Gpd M=m$. Since any $m$th $n$-syzygy of
$K_1$ is an $(m+1)$st $n$-syzygy of $M$, we have
$\Gpd K_1\leq m$ by Proposition~\ref{int:gpd-syzygy}.
Since $Q_{n-1}$ is projective and
$Q_{n-1}\oplus K_1\cong G_1\oplus X$, we have $\Gpd(G_1\oplus X)\leq m$.
It follows from the direct sum of projective
$n$-resolutions of $G_1$ and $X$ and
Proposition~\ref{int:gpd-syzygy} that $\Omega_n^m G_1\oplus\Omega_n^m X\in\G$.
By Theorem~\ref{int:gp-direct-summands}, we have
$\Omega_n^m X\in\G$. Thus $X\in\widehat{\G}$.
It follows from Proposition~\ref{int:finite-pd}
that $\pd X<\infty$.
\end{proof}

\begin{proposition}\label{int:gp-approximation-sequence}
Assume that $n\geq 2$. Let $M$ be an object in
$\widehat{\G}$ and let $f:G_M\to M$ be a right
$\G$-approximation of $M$.
Then there exists an $n$-exact sequence
\[
  X\longrightarrow P_{n-1}\longrightarrow\cdots
  \longrightarrow P_1\longrightarrow G_M
  \stackrel{f}{\longrightarrow}M
\]
with $\pd X<\infty$ and all $P_i\in\Pp$ if and only if
$\En^1(f,N)$ is epic for any $N\in\C$.
\end{proposition}

\begin{proof}
Assume that there exists an $n$-exact sequence as above.
For any $N\in\C$, it follows from Lemma~\ref{intr:balanced}
that we have an exact sequence
\[
  \En^1(M,N)\stackrel{\En^1(f,N)}{\longrightarrow}
  \En^1(G_M,N)\longrightarrow\En^1(P_1,N)=0.
\]
Hence $\En^1(f,N)$ is epic.

Conversely, assume that $\En^1(f,N)$ is epic for any
$N\in\C$. By Lemma~\ref{int:gp-comparison}(2),
we have the following chain map
\[
\xymatrix{
  \mathbf Q': \ar[d]_{\varphi^\bullet}
  & G_1 \ar[r]^{a} \ar[d]_{u}
  & Q'_{n-1} \ar[r] \ar[d]^{v_{n-1}}
  & \cdots \ar[r]
  & Q'_0 \ar[r]^{b} \ar[d]^{v_0}
  & G_M \ar[d]^f \\
  \mathbf Q:
  & K_1 \ar[r]
  & Q_{n-1} \ar[r]
  & \cdots \ar[r]
  & Q_0 \ar[r]^{p}
  & M,
}
\]
where both rows are projective $n$-blocks and $G_1\in\G$. For any $P\in\Pp$, we have a short exact sequence
of complexes
\[
  0\longrightarrow\C(P,\mathbf Q)
  \longrightarrow\C(P,\operatorname{Cone}(\varphi^\bullet))
  \longrightarrow\C(P,\mathbf Q')[1]
  \longrightarrow 0.
\]
Since both $\C(P,\mathbf Q)$ and $\C(P,\mathbf Q')$
are exact by Lemma~\ref{pre:n-exact-criterion},
it follows from \cite[Lemma~3.4(ii)]{Luo} that
$\C(P,\operatorname{Cone}(\varphi^\bullet))$
is exact.  Hence the mapping cone 
\[
\begin{aligned}
  \operatorname{Cone}(\varphi^\bullet)\colon  G_1
  \stackrel{\left[\begin{smallmatrix}
    -a\\u
  \end{smallmatrix}\right]}{\to}
  Q'_{n-1}\oplus K_1
  \to\cdots \to Q'_1\oplus Q_2\stackrel{d}\to Q'_0\oplus Q_1
  \stackrel{\left[\begin{smallmatrix}
  -b&0\\v_0&c
\end{smallmatrix}\right]}{\to}G_M\oplus Q_0
  \stackrel{[f\;p]}{\to}M
\end{aligned}
\]
is $\C(\Pp,-)$-exact. 

Since $f$ is a right $\G$-approximation of $M$ and
$Q_0\in\Pp\subseteq\G$, there exists a morphism
$g:Q_0\to G_M$ such that $fg=p$. Note that
$[f\;p]\left[\begin{smallmatrix}
  -g\\1
\end{smallmatrix}\right]=0$.
It follows from the $\C(Q_0,-)$-exactness of
$\operatorname{Cone}(\varphi^\bullet)$ that there
exists a morphism
$\left[\begin{smallmatrix}
  h\\t
\end{smallmatrix}\right]:Q_0\to Q'_0\oplus Q_1$
such that $\left[\begin{smallmatrix}
    -b&0\\v_0&c
  \end{smallmatrix}\right]
  \left[\begin{smallmatrix}
    h\\t
  \end{smallmatrix}\right]
  =\left[\begin{smallmatrix}
    -g\\1
  \end{smallmatrix}\right]$.
Hence $[v_0\;c]\left[\begin{smallmatrix}
  h\\t
\end{smallmatrix}\right]=1$, so
$\left[\begin{smallmatrix}
  h\\t
\end{smallmatrix}\right]$ is a section.
Since $\C$ has split idempotents, we have a split short
exact sequence
\[
  0\longrightarrow Q_0
  \stackrel{\left[\begin{smallmatrix}
    h\\t
  \end{smallmatrix}\right]}{\longrightarrow}
  Q'_0\oplus Q_1
  \stackrel{x}{\longrightarrow}
  P_1\longrightarrow 0
\]
with $P_1\in\Pp$.  By
Lemma~\ref{int:approximation-section}, the morphism
$\left[\begin{smallmatrix}
  -a\\u
\end{smallmatrix}\right]$ is a section.
Hence we have a split short exact sequence
\[
  0\longrightarrow G_1
  \stackrel{\left[\begin{smallmatrix}
    -a\\u
  \end{smallmatrix}\right]}{\longrightarrow}
  Q'_{n-1}\oplus K_1
  \stackrel{y}{\longrightarrow}
  X\longrightarrow 0
\]
with $\pd X<\infty$. Note that
\[
  [1\;g]\left[\begin{smallmatrix}
    -b&0\\v_0&c
  \end{smallmatrix}\right]
  \left[\begin{smallmatrix}
    h\\t
  \end{smallmatrix}\right]
  =[1\;g]\left[\begin{smallmatrix}
    -g\\1
  \end{smallmatrix}\right]=0
\]
and $f[1\;g]=[f\;p]$.
Since $x$ is a cokernel of
$\left[\begin{smallmatrix}
  h\\t
\end{smallmatrix}\right]$, there exists a unique
morphism $s:P_1\to G_M$ such that $sx=[1\;g]\left[\begin{smallmatrix}
    -b&0\\v_0&c
  \end{smallmatrix}\right]$.
It follows from the cokernel property of $y$
and the equality $f[1\;g]=[f\;p]$ that we have
the following commutative diagram of complexes with split exact columns
\[
\xymatrix@C=1.35em@R=2.8em{
  G_1 \ar[r]^{1} \ar@{=}[d]
  & G_1 \ar[r]
    \ar[d]_{\left[\begin{smallmatrix}
      -a\\u
    \end{smallmatrix}\right]}
  & 0 \ar[r] \ar[d]
  & \cdots \ar[r]
  & 0 \ar[r] \ar[d]
  & Q_0 \ar[r]^{1}
    \ar[d]_{\left[\begin{smallmatrix}
      h\\t
    \end{smallmatrix}\right]}
  & Q_0 \ar[r]
    \ar[d]^{\left[\begin{smallmatrix}
      -g\\1
    \end{smallmatrix}\right]}
  & 0 \ar[d] \\
  G_1
  \ar[r]^-{\left[\begin{smallmatrix}
    -a\\u
  \end{smallmatrix}\right]}
  \ar[d]
  & Q'_{n-1}\oplus K_1
  \ar[r] \ar[d]_{y}
  & Q'_{n-2}\oplus Q_{n-1}
  \ar[r] \ar@{=}[d]
  & \cdots \ar[r]
  & Q'_1\oplus Q_2
  \ar[r]^{d} \ar@{=}[d]
  & Q'_0\oplus Q_1
  \ar[r]^-{\left[\begin{smallmatrix}
    -b&0\\v_0&c
  \end{smallmatrix}\right]}
  \ar[d]_{x}
  & G_M\oplus Q_0
  \ar[r]^-{[f\;p]}
  \ar[d]_{[1\;g]}
  & M \ar@{=}[d] \\
  0 \ar[r]
  & X \ar[r]
  & Q'_{n-2}\oplus Q_{n-1}
  \ar[r]
  & \cdots \ar[r]
  & Q'_1\oplus Q_2
  \ar[r]^{xd}
  & P_1 \ar[r]^{s}
  & G_M \ar[r]^{f}
  & M.
}
\]
For any $P\in\Pp$, applying the functor $\C(P,-)$
to the above commutative diagram, we get a short
exact sequence of complexes of abelian groups.
Since the first two rows are $\C(\Pp,-)$-exact,
so is the third row by \cite[Lemma~3.4(ii)]{Luo}. Let $P_i=Q'_{i-1}\oplus Q_i$ for $2\leq i\leq n-1$.
It follows from Lemma~\ref{pre:n-exact-criterion}
that
\[
  X\longrightarrow P_{n-1}\longrightarrow\cdots
  \longrightarrow P_1
  \stackrel{s}{\longrightarrow}G_M
  \stackrel{f}{\longrightarrow}M
\]
is an $n$-exact sequence.
\end{proof}
\begin{theorem}\label{int:gp-approximation-criterion}
Assume that $n\geq 2$. Let $M$ be an object in
$\widehat{\G}$. Then the following statements are
equivalent.

(1) There exists an $n$-exact sequence
\[
  X\longrightarrow G_{n-1}\longrightarrow\cdots
  \longrightarrow G_1\stackrel{d}{\longrightarrow}G_0
  \stackrel{f}{\longrightarrow}M
\]
with $\pd X<\infty$ and all $G_i\in\G$, where $f$
is a right $\G$-approximation of $M$.

(2) There exists an $n$-exact sequence
\[
  X\longrightarrow P_{n-1}\longrightarrow\cdots
  \longrightarrow P_1\longrightarrow G
  \stackrel{g}{\longrightarrow}M
\]
with $\pd X<\infty$, $G\in\G$ and all $P_i\in\Pp$,
where $g$ is a right $\G$-approximation of $M$.

(3) $M$ admits a first $n$-syzygy
$\Omega_n M\cong G'\oplus X$ with $G'\in\G$
and $\pd X<\infty$.

Moreover, if $\Gpd M=m\geq 1$, then $\pd X=m-1$
in both (1) and (2).
\end{theorem}

\begin{proof}
$(1)\Rightarrow(2)$.
Let $g:G\to M$ be any right $\G$-approximation
of $M$ satisfying the condition in
Theorem~\ref{int:gp-approximation}(2).
Such an approximation exists by
Theorem~\ref{int:gp-approximation}.
Since both $f$ and $g$ are right $\G$-approximations
of $M$, there exist morphisms $a:G\to G_0$ and
$b:G_0\to G$ such that $fa=g$ and $gb=f$.
Note that $g(1-ba)=0$ and $gbd=fd=0$.
It follows from the choice of $g$ that both
morphisms $1-ba$ and $bd$ factor through
projective objects.
Hence, for any $N\in\C$, we have
\[
  \En^1(a,N)\En^1(b,N)=1
  \quad\text{and}\quad
  \En^1(d,N)\En^1(b,N)=0.
\]
Since $gb=f$, we have the following commutative diagram
\[
\xymatrix@C=3.5em@R=2.5em{
  \En^1(M,N)
  \ar[r]^{\En^1(g,N)} \ar@{=}[d]
  & \En^1(G,N)
  \ar[r] \ar[d]^{\En^1(b,N)}
  & 0 \ar[d] \\
  \En^1(M,N)
  \ar[r]^{\En^1(f,N)}
  & \En^1(G_0,N)
  \ar[r]^{\En^1(d,N)}
  & \En^1(G_1,N),
}
\]
where the second row is exact by Lemma~\ref{intr:balanced}.
Since $\En^1(b,N)$ is monic, it follows by a
simple diagram chase that $\En^1(g,N)$ is epic.  Hence (2) follows from
Proposition~\ref{int:gp-approximation-sequence}.

$(2)\Rightarrow(3)$.
By Proposition~\ref{int:gp-approximation-sequence},
$\En^1(g,N)$ is epic for any $N\in\C$.
It follows from Lemma~\ref{int:gp-comparison}(2)
that we have the following commutative diagram
\[
\xymatrix@C=2em@R=2em{
  G' \ar[r] \ar[d]
  & Q_{n-1} \ar[r] \ar[d]
  & \cdots \ar[r]
  & Q_0 \ar[r] \ar[d]
  & G \ar[d]^{g} \\
  K_1 \ar[r]
  & P'_{n-1} \ar[r]
  & \cdots \ar[r]
  & P'_0 \ar[r]
  & M,
}
\]
where both rows are projective $n$-blocks and $G'\in\G$.
By Lemma~\ref{int:approximation-section}, there
exists an object $X'$ in $\C$ with $\pd X'<\infty$
such that $Q_{n-1}\oplus K_1\cong G'\oplus X'$. It follows from the direct sum of the second row
and the split $n$-exact sequence
\[
  Q_{n-1}\stackrel{1}{\longrightarrow}Q_{n-1}
  \longrightarrow 0\longrightarrow\cdots
  \longrightarrow 0
\]
that $Q_{n-1}\oplus K_1$ is a first $n$-syzygy
of $M$. Hence (3) holds.

$(3)\Rightarrow(1)$.
Since $G'\in\G$, it follows from
Lemma~\ref{int:gp-comparison}(1) that we have
the following commutative diagram
\[
\xymatrix{
  G'\oplus X \ar[r] \ar@{=}[d]
  & Q_{n-1}\oplus X \ar[r] \ar[d]
  & \cdots \ar[r]
  & Q_0 \ar[r] \ar[d]
  & H \ar[d] \\
  G'\oplus X \ar[r]
  & P'_{n-1} \ar[r]
  & \cdots \ar[r]
  & P'_0 \ar[r]
  & M,
}
\]
where $H\in\G$, the second row is a projective
$n$-block of $M$ and the first row is the direct
sum of a projective $n$-block starting at $G'$
and the split $n$-exact sequence
\[
X\stackrel{1}{\longrightarrow}X\longrightarrow 0
\longrightarrow\cdots\longrightarrow 0.
\]
By Proposition~\ref{pre:n-pushout-pullback}(2),
we have an $n$-exact sequence
\[
  Q_{n-1}\oplus X
  \longrightarrow G_{n-1}\longrightarrow\cdots
  \longrightarrow G_1{\longrightarrow}G_0
  \stackrel{f}{\longrightarrow}M,
\]
where $G_i=Q_{i-1}\oplus P'_i$ for
$1\leq i\leq n-1$ and $G_0=H\oplus P'_0$.
Clearly, all $G_i\in\G$. Let $G''$ be any object in $\G$.
Since $\pd(Q_{n-1}\oplus X)<\infty$, we have
$\En^1(G'',Q_{n-1}\oplus X)=0$ by
Proposition~\ref{int:finite-pd}.
It follows from Lemma~\ref{intr:balanced} that
we have an exact sequence
\[
  \C(G'',G_0)
  \stackrel{\C(G'',f)}{\longrightarrow}
  \C(G'',M)\longrightarrow
  \En^1(G'',Q_{n-1}\oplus X)=0.
\]
Hence $\C(G'',f)$ is epic.
Thus $f$ is a right $\G$-approximation of $M$.
Hence (1) holds.

Moreover, assume that $\Gpd M=m\geq 1$.
Since $\pd X<\infty$, we have $X\in\widehat{\G}$.
Let $P$ be an object in $\Pp$.
By Lemma~\ref{intr:gp-hom-exact}(1), we have
$\En^i(G'',P)=0$ for any $G''\in\G$ and $i\geq 1$.
Since $\Pp\subseteq\G$, it follows from
Lemma~\ref{intr:balanced} by dimension shifting that
\[
  \En^i(X,P)\cong\En^{i+1}(M,P)
\]
for any $i\geq 1$ in both (1) and (2).
By Theorem~\ref{int:gpd-vanishing}, we have
$\Gpd X\leq m-1$ and $m-1\leq\Gpd X$.
Hence $\Gpd X=m-1$. Since $\pd X<\infty$,
it follows from Proposition~\ref{int:finite-pd}
that $\pd X=\Gpd X=m-1$.
\end{proof}

The following example shows that the assumption
$n\geq 2$ in Proposition~\ref{int:gp-approximation-sequence}
and Theorem~\ref{int:gp-approximation-criterion}
cannot be omitted.

\begin{example}\label{int:ex-n-ge-2}
Let $n=1$ and let $R=k[[x,y,z]]/(z^2-xy)$, where
$k$ is a field. Let $\C=\Mod\text{-}R$ and $M=k$.
Note that $R$ is a two-dimensional hypersurface
(see \cite[Example~3.5]{CD}). In particular,
$R$ is Gorenstein and $\operatorname{depth}R=2$.
It follows from \cite[Example~1.22 and
Theorem~2.19]{CFH} that $\pd_R M=\infty$ and $\Gpd_R M<\infty$.
Moreover, for any non-zero $G\in\G$, we have
\[
  \operatorname{depth}_R G
  \geq\operatorname{depth}R-\Gpd_R G=2
\]
by \cite[Theorem 4.22 and Theorem 4.23]{CFH}.
Hence $\Ext_R^1(M,G)=0$ for any $G\in\G$. By \cite[Theorem~2.10]{Holm}, there exists a short
exact sequence
\[
  0\longrightarrow X
  \stackrel{g}{\longrightarrow}G_M
  \stackrel{f}{\longrightarrow}M\longrightarrow 0
\]
with $\pd_R X<\infty$ and $f$ a right
$\G$-approximation of $M$.

(1) Since $\pd_R M=\infty$ and $\pd_R X<\infty$,
we have $G_M\notin\Pp$. Hence there exists a
non-split short exact sequence
\[
  0\longrightarrow G_1\longrightarrow P
  \longrightarrow G_M\longrightarrow 0
\]
with $P\in\Pp$ and $G_1\in\G$.
Thus $\Ext_R^1(G_M,G_1)\neq 0$.
On the other hand, $\Ext_R^1(M,G_1)=0$.
Hence $\Ext_R^1(f,G_1)$ is not epic.
This shows that the necessity in
Proposition~\ref{int:gp-approximation-sequence}
does not hold for $n=1$.

(2) Clearly, both (1) and (2) of
Theorem~\ref{int:gp-approximation-criterion}
hold for $M$. Assume that (3) holds.
Then there exists a short exact sequence
\[
  0\longrightarrow G'\oplus X'
  \stackrel{a}{\longrightarrow}P'
  \longrightarrow M\longrightarrow 0
\]
with $G'\in\G$, $\pd_R X'<\infty$ and $P'\in\Pp$.
Applying the functor $\Hom_R(-,G')$ to the above
short exact sequence, we have an exact sequence
\[
  \Hom_R(P',G')
  \stackrel{\Hom_R(a,G')}{\longrightarrow}
  \Hom_R(G'\oplus X',G')
  \longrightarrow\Ext_R^1(M,G')=0.
\]
Hence there exists a morphism $b:P'\to G'$
such that $ba=[1\;0]$.
Thus $G'$ is a direct summand of $P'$ and hence
is projective. It follows that $\pd_R M<\infty$,
a contradiction.
Consequently, $(2)\Rightarrow(3)$ in
Theorem~\ref{int:gp-approximation-criterion}
does not hold for $n=1$.

Note that $\Ext_R^1(G,g)=0$ for any
$G\in\G$ by Proposition~\ref{int:finite-pd}.
However, it follows from (1) and the exact sequence
\[
  \Ext_R^1(M,G_1)
  \stackrel{\Ext_R^1(f,G_1)}{\longrightarrow}
  \Ext_R^1(G_M,G_1)
  \stackrel{\Ext_R^1(g,G_1)}{\longrightarrow}
  \Ext_R^1(X,G_1)
\]
that $\Ext_R^1(g,G_1)\neq 0$.
\end{example}

Dually, we have the corresponding results for Gorenstein injective
objects, Gorenstein injective dimension and left
$\mathcal{GI}$-approximations.

\section{Gorenstein ideals and ideal cotorsion pairs}
\label{sec:ideals}

\quad~In this section, we study the ideals 
with Gorenstein projective and Gorenstein injective
objects in $\C$ and give some characterizations of
the  $n$-ideal cotorsion pairs.

Denote by $\operatorname{Mor}(\C)$ the class of all
morphisms in $\C$. Recall that a class
$\mathcal J\subseteq\operatorname{Mor}(\C)$ is called
an \emph{ideal} of $\C$ if the following conditions
hold (see \cite{FGHT,ASIdeal}).

(1) $\mathcal J(A,B)=\mathcal J\cap\C(A,B)$ is a
subgroup of $\C(A,B)$ for any $A,B\in\C$.

(2) If $f\in\mathcal J$, then $bfa\in\mathcal J$
for any morphisms $a$ and $b$ in $\C$ whenever
the composition is defined.

By Lemma~\ref{intr:gp-hom-exact}(1), if a morphism
$f$ in $\C$ factors through a projective object,
then $\En^1(G,f)=0$ for any $G\in\G$.
However, Example~\ref{int:ex-n-ge-2} shows that
the converse does not hold in general.
This motivates the following definition.

\begin{definition}\label{ideal:gorenstein-ideals}
We define
\[
  \mathcal J_{\G}
  =\{f\in\operatorname{Mor}(\C)\mid
  \En^1(G,f)=0\text{ for any }G\in\G\}
\]
and dually,
\[
  \mathcal J_{\mathcal{GI}}
  =\{f\in\operatorname{Mor}(\C)\mid
  \En^1(f,H)=0\text{ for any }H\in\mathcal{GI}\}.
\]
\end{definition}

It is easy to see that both $\mathcal J_{\G}$ and
$\mathcal J_{\mathcal{GI}}$ are ideals of $\C$.
Note that for any $M\in\widehat{\G}$, we have
$1_M\in\mathcal J_{\G}$ if and only if $\pd M<\infty$
by Proposition~\ref{int:finite-pd}.

\begin{proposition}\label{ideal:gp-characterization}
Let $f:A\to B$ be a morphism in $\C$.
Consider the following conditions.

(1) $f\in\mathcal J_{\G}$.

(2) For any morphism $g:G\to A$ with $G\in\G$, the morphism
$fg$ factors through a projective object.

(3) For any right $\G$-approximation $p:G_A\to A$
of $A$, the morphism $fp$ factors through a projective object.

Then (1) and (2) are equivalent.
If $A\in\widehat{\G}$, then all three conditions
are equivalent.
\end{proposition}

\begin{proof}
$(1)\Rightarrow(2)$.
Let $g:G\to A$ be a morphism in $\C$ with $G\in\G$.
Then there exists a $\C(-,\Pp)$-exact projective
$n$-block
\[
  G\stackrel{a}{\longrightarrow}P_{n-1}
  \longrightarrow\cdots\longrightarrow P_0
  \longrightarrow G'
\]
with $G'\in\G$. By Lemma~\ref{intr:balanced},
we have the following commutative diagram with
exact rows
\[
\xymatrix{
  \C(P_{n-1},A)
  \ar[r]^{\C(a,A)} \ar[d]_{\C(P_{n-1},f)}
  & \C(G,A)
  \ar[r]^{\delta} \ar[d]^{\C(G,f)}
  & \En^1(G',A)
  \ar[r] \ar[d]^{\En^1(G',f)}
  & \En^1(P_0,A)=0 \ar[d] \\
  \C(P_{n-1},B)
  \ar[r]^{\C(a,B)}
  & \C(G,B)
  \ar[r]^{\delta'}
  & \En^1(G',B)
  \ar[r]
  & \En^1(P_0,B)=0.
}
\]
Since $G'\in\G$, we have
\[
  \delta'(fg)=\En^1(G',f)\delta(g)=0.
\]
Hence $fg=ha$ for some $h:P_{n-1}\to B$.
Thus (2) holds.

$(2)\Rightarrow(1)$.
Let $G'$ be an object in $\G$.
Similarly, we have the above commutative diagram
with $G\in\G$.
For any $g\in\C(G,A)$, by (2), we have $fg=vu$
for some $u:G\to P$ and $v:P\to B$ with $P\in\Pp$.
Since the above projective $n$-block is
$\C(-,\Pp)$-exact, $\C(a,P)$ is epic.
Hence we have the following commutative diagram
\[
\xymatrix{
  P_{n-1} \ar[dr]_{w}
  & G \ar[l]_{a} \ar[r]^{g} \ar[d]^{u}
  & A \ar[d]^{f} \\
  & P \ar[r]^{v}
  & B.
}
\]
It follows that
\[
  \En^1(G',f)\delta(g)
  =\delta'(fg)
  =\delta'(vu)
  =\delta'(vwa)=0.
\]
Since $\delta$ is epic, we have $\En^1(G',f)=0$.
Thus $f\in\mathcal J_{\G}$.

$(2)\Rightarrow(3)$ is clear.

$(3)\Rightarrow(2)$.
Assume that $A\in\widehat{\G}$.
By Theorem~\ref{int:gp-approximation}, there exists
a right $\G$-approximation $p:G_A\to A$ of $A$.
Let $g:G\to A$ be a morphism in $\C$ with $G\in\G$.
Then $g=ph$ for some $h:G\to G_A$.
By (3), we have the following commutative diagram
\[
\xymatrix{
  G \ar[r]^{h} \ar[dr]_{g}
  & G_A \ar[r]^{u} \ar[d]_{p}
  & P \ar[d]^{v} \\
  & A \ar[r]^{f}
  & B,
}
\]
where $P\in\Pp$.
Hence $fg=fph=vuh$.
Thus (2) holds.
\end{proof}

\begin{proposition}\label{int:ideal-inclusion}
Let $f:A\to B$ be a morphism in $\C$.
Then the following hold.

(1) If $A\in\widehat{\G}$ and $f\in\mathcal J_{\G}$,
then $f\in\mathcal J_{\mathcal{GI}}$.

(2) If $B\in\widehat{\mathcal{GI}}$ and
$f\in\mathcal J_{\mathcal{GI}}$, then
$f\in\mathcal J_{\G}$.
\end{proposition}

\begin{proof}
We only prove (1). The proof of (2) is dual.

Let $\Gpd A=m$. By Theorem~\ref{int:gp-approximation},
there exists a right $\G$-approximation $p:G_A\to A$
of $A$ such that for $m\geq 1$, we have the following
commutative diagram
\[
\xymatrix@C=2em@R=2em{
  K_m \ar[r] \ar@{=}[d]
  & P'_{mn-1} \ar[r] \ar[d]
  & \cdots \ar[r]
  & P'_0 \ar[r] \ar[d]
  & G_A \ar[d]^{p} \\
  K_m \ar[r]
  & P_{mn-1} \ar[r]
  & \cdots \ar[r]
  & P_0 \ar[r]
  & A,
}
\]
where both rows are obtained by splicing $m$
projective $n$-blocks.
For $m=0$, let $G_A=K_0=A$ and $p=1_A$. Let $H$ be an object in $\mathcal{GI}$ and let
$H_0=H$. Then there exist injective $n$-blocks
\[
  H_{i+1}\longrightarrow I_{in+n-1}
  \longrightarrow\cdots\longrightarrow I_{in}
  \longrightarrow H_i
\]
with all $H_i\in\mathcal{GI}$ for $0\leq i<m$.
It follows from Lemma~\ref{intr:balanced} by
dimension shifting that we have the following
commutative diagram
\[
\xymatrix{
  \En^1(A,H)
  \ar[r]^{\cong}
  \ar[d]_{\En^1(p,H)}
  & \En^{m+1}(A,H_m)
  \ar[d]^{\En^{m+1}(p,H_m)}
  & \En^1(K_m,H_m)
  \ar[l]_{\cong} \ar@{=}[d] \\
  \En^1(G_A,H)
  \ar[r]^{\cong}
  & \En^{m+1}(G_A,H_m)
  & \En^1(K_m,H_m)
  \ar[l]_{\cong}.
}
\]
Thus $\En^1(p,H)$ is an isomorphism.
Since $f\in\mathcal J_{\G}$, $fp$ factors through
a projective object by Proposition~\ref{ideal:gp-characterization}.
Hence
\[
  \En^1(p,H)\En^1(f,H)=\En^1(fp,H)=0
\]
by Lemma~\ref{pre:factor-through-projective}.
It follows that $\En^1(f,H)=0$.
Thus $f\in\mathcal J_{\mathcal{GI}}$.
\end{proof}

\begin{corollary}\label{int:ideal-equality}
For any $A\in\widehat{\G}$ and
$B\in\widehat{\mathcal{GI}}$, we have $\mathcal J_{\G}(A,B)
  =\mathcal J_{\mathcal{GI}}(A,B)$.
In particular, for any object
$M\in\widehat{\G}\cap\widehat{\mathcal{GI}}$,
we have $\pd M<\infty$ if and only if
$\operatorname{id} M<\infty$.
\end{corollary}

\begin{proof}
The first assertion follows from
Proposition~\ref{int:ideal-inclusion}. Let $M\in\widehat{\G}\cap\widehat{\mathcal{GI}}$.
For any $G\in\G$, we have
\[
  \En^1(G,1_M)=1_{\En^1(G,M)}.
\]
Hence $1_M\in\mathcal J_{\G}$ if and only if
$\En^1(G,M)=0$ for any $G\in\G$.
It follows from Proposition~\ref{int:finite-pd}
that $1_M\in\mathcal J_{\G}$ if and only if
$\pd M<\infty$.
Dually, $1_M\in\mathcal J_{\mathcal{GI}}$
if and only if $\operatorname{id} M<\infty$.
Since
$\mathcal J_{\G}(M,M)=\mathcal J_{\mathcal{GI}}(M,M)$,
we are done.
\end{proof}

Let $\mathcal X$ be a full additive subcategory of
$\C$. We denote by $[\mathcal X]$ the ideal of all
morphisms in $\C$ which factor through an object
in $\mathcal X$. Let $f:A\to B$ and $g:X\to Y$ be morphisms in $\C$.
Since $\En^i(-,-)$ is an additive bifunctor for
any $i\geq 1$, we have the following commutative
diagram
\[
\xymatrix@C=4em{
  \En^i(B,X)
  \ar[r]^{\En^i(f,X)}
  \ar[d]_{\En^i(B,g)}
  & \En^i(A,X)
  \ar[d]^{\En^i(A,g)} \\
  \En^i(B,Y)
  \ar[r]^{\En^i(f,Y)}
  & \En^i(A,Y).
}
\]
For any $C\in\C$, we write $f^*=\En^i(f,C)$
and $g_*=\En^i(C,g)$. We denote by
\[
  \En^i(f,g):\En^i(B,X)\longrightarrow\En^i(A,Y)
\]
the homomorphism such that
\[
  \En^i(f,g)(\eta)=g_*f^*\eta=f^*g_*\eta
\]
for any $\eta\in\En^i(B,X)$.

\begin{proposition}\label{int:ideal-orthogonality}
Let $M$ be an object in $\C$ admitting a right
$\G$-approximation and let $f:A\to M$ be a morphism
in $\C$. Then the following statements are equivalent.

(1) $f\in[\G]$.

(2) $\En^i(f,g)=0$ for any $g\in\mathcal J_{\G}$
and $i\geq 1$.

(3) $\En^1(f,g)=0$ for any $g\in\mathcal J_{\G}$.
\end{proposition}

\begin{proof}
$(1)\Rightarrow(2)$.
Since $f\in[\G]$, there exist morphisms $a:A\to G$
and $b:G\to M$ with $G\in\G$ such that $f=ba$.
Let $g:X\to Y$ be a morphism in $\mathcal J_{\G}$.
Since $\Omega_n^{i-1}G\in\G$ for any $i\geq 1$,
we have $\En^1(\Omega_n^{i-1}G,g)=0$.
It follows from Lemma~\ref{intr:balanced} by
dimension shifting that $\En^i(G,g)=0$.
Hence, for any $\eta\in\En^i(M,X)$, we have
\[
\begin{aligned}
  \En^i(f,g)(\eta)
  =g_*f^*\eta=g_*a^*b^*\eta=a^*g_*b^*\eta
   =a^*\big(\En^i(G,g)(b^*\eta)\big)=0.
\end{aligned}
\]

$(2)\Rightarrow(3)$ is clear.

$(3)\Rightarrow(1)$.
Let $p:G_M\to M$ be a right $\G$-approximation
of $M$ and let
\[
  \Omega_n M\longrightarrow P_{n-1}
  \longrightarrow\cdots\longrightarrow P_0
  \stackrel{x}{\longrightarrow}M
\]
be a projective $n$-block of $M$.
Since $P_0\in\Pp\subseteq\G$, there exists a
morphism $y:P_0\to G_M$ such that $py=x$.
Hence $p$ is epic.
By $\mathrm{(A2)}^{\mathrm{op}}$, there exists
an $n$-exact sequence ending in $p$.
It follows from the projectivity of the $P_i$
and the $n$-kernel property that we have the
following commutative diagram with $n$-exact rows
\[
\xymatrix{
  \Omega_n M \ar[r] \ar[d]_{u}
  & P_{n-1} \ar[r] \ar[d]
  & \cdots \ar[r]
  & P_0 \ar[r]^{x} \ar[d]^{y}
  & M \ar@{=}[d] \\
  K \ar[r]
  & X_{n-1} \ar[r]
  & \cdots \ar[r]
  & G_M \ar[r]^{p}
  & M.
}
\]

We claim that $u\in\mathcal J_{\G}$.
For any $G\in\G$, it follows from
Lemma~\ref{intr:balanced} that we have the
following commutative diagram with exact rows
\[
\xymatrix@C=3em{
  \C(G,P_0)
  \ar[r]^{\C(G,x)} \ar[d]_{\C(G,y)}
  & \C(G,M)
  \ar[r]^{\delta_G} \ar@{=}[d]
  & \En^1(G,\Omega_n M)
  \ar[r] \ar[d]^{\En^1(G,u)}
  & \En^1(G,P_{n-1}) \ar[d] \\
  \C(G,G_M)
  \ar[r]^{\C(G,p)}
  & \C(G,M)
  \ar[r]^{\delta'_G}
  & \En^1(G,K)
  \ar[r]
  & \En^1(G,X_{n-1}).
}
\]
Since $\En^1(G,P_{n-1})=0$ by
Lemma~\ref{intr:gp-hom-exact}(1), $\delta_G$
is epic. On the other hand, since $p$ is a right
$\G$-approximation of $M$, $\C(G,p)$ is epic.
Hence $\delta'_G=0$. It follows that
\[
  \En^1(G,u)\delta_G=\delta'_G=0.
\]
Thus $\En^1(G,u)=0$ and $u\in\mathcal J_{\G}$. 

By Lemma~\ref{intr:balanced} and the naturality
of the connecting morphisms, we have the following
commutative diagram with the second row exact
\[
\xymatrix@C=3em{
  & \C(M,M)
  \ar[r]^-{\delta_M} \ar[d]_{\C(f,M)}
  & \En^1(M,\Omega_n M)
  \ar[d]^{\En^1(f,u)} \\
  \C(A,G_M)
  \ar[r]^{\C(A,p)}
  & \C(A,M)
  \ar[r]^-{\delta'_A}
  & \En^1(A,K).
}
\]
Since $u\in\mathcal J_{\G}$, we have
$\En^1(f,u)=0$ by (3). Hence $\delta'_A(f)
  =\En^1(f,u)\delta_M(1_M)=0$.
Thus there exists a morphism $h:A\to G_M$
such that $f=ph$. Hence $f\in[\G]$.
\end{proof}

Let $\mathscr I$ and $\mathscr J$ be two ideals
of $\C$. Following \cite[Notation~3.2]{ASIdeal},
we write
\[
\begin{aligned}
  {}^\perp\mathscr J
  &=\{f\mid \En^1(f,g)=0
  \text{ for any }g\in\mathscr J\},\\
  \mathscr I^\perp
  &=\{g\mid \En^1(f,g)=0
  \text{ for any }f\in\mathscr I\}.
\end{aligned}
\]
It is easy to see that both ${}^\perp\mathscr J$
and $\mathscr I^\perp$ are ideals of $\C$.

\begin{remark}\label{int:gp-orthogonal}
Let $f:A\to B$ and $g:X\to Y$ be any morphisms in
$[\G]$ and $\mathcal J_{\G}$, respectively.
It follows from the proof of $(1)\Rightarrow(2)$
in Proposition~\ref{int:ideal-orthogonality} that $\En^i(f,g)=0$
for any $i\geq 1$.
Hence $\mathcal J_{\G}\subseteq[\G]^\perp$ and
$[\G]\subseteq{}^\perp\mathcal J_{\G}$.

Conversely, let $g:X\to Y$ be any morphism in
$[\G]^\perp$.
For any $G\in\G$, since $1_G\in[\G]$, we have
$\En^1(G,g)=\En^1(1_G,g)=0$.
Hence $g\in\mathcal J_{\G}$.
Thus $[\G]^\perp=\mathcal J_{\G}$.
\end{remark}

\begin{definition}[{\cite[Definition~3.5]{ASIdeal}}]
\label{int:ideal-cotorsion}
Let $\mathscr I$ and $\mathscr J$ be two ideals
of $\C$. A pair $(\mathscr I,\mathscr J)$ is called
an \emph{$n$-ideal cotorsion pair} if $\mathscr I={}^\perp\mathscr J$ and $\mathscr J=\mathscr I^\perp$.
\end{definition}

\begin{definition}
  An $n$-ideal cotorsion pair $(\mathscr I,\mathscr J)$
is called \emph{hereditary} if $\En^i(f,g)=0$
for any $f\in\mathscr I$, $g\in\mathscr J$
and $i\geq 1$.
\end{definition}

\begin{definition}[{\cite[Section~3]{ASIdeal}}]
\label{int:ideal-precover}
Let $\mathscr I$ be an ideal of $\C$ and let
$M$ be an object in $\C$.
A morphism $f:A\to M$ in $\mathscr I$ is called
an \emph{$\mathscr I$-precover} of $M$ if the
sequence
\[
  \C(B,A)\stackrel{\C(B,f)}{\longrightarrow}
  \mathscr I(B,M)\longrightarrow 0
\]
is exact for any $B\in\C$.
The ideal $\mathscr I$ is called \emph{precovering}
if any object in $\C$ admits an $\mathscr I$-precover.

Dually, we can define $\mathscr I$-preenvelopes
and preenveloping ideals.
\end{definition}

\begin{remark}\label{int:approximation-precover}
Let $\mathcal X$ be a full additive subcategory
of $\C$ and let $M$ be an object in $\C$.
Then $M$ admits a right $\mathcal X$-approximation
if and only if $M$ admits an $[\mathcal X]$-precover.

The necessity follows directly from the definitions.
Conversely, let $f:A\to M$ be an $[\mathcal X]$-precover
of $M$. Since $f\in[\mathcal X]$, we have $f=ba$
for some $a:A\to X$ and $b:X\to M$ with
$X\in\mathcal X$.
For any morphism $g:X'\to M$ with $X'\in\mathcal X$,
we have $g\in[\mathcal X]$. Hence there exists
a morphism $h:X'\to A$ such that the following
diagram is commutative
\[
\xymatrix{
  X' \ar[r]^{h} \ar[dr]_{g}
  & A \ar[r]^{a} \ar[d]^{f}
  & X \ar[dl]^{b} \\
  & M.
}
\]
Thus $b$ is a right $\mathcal X$-approximation of $M$.

Dually, $M$ admits a left $\mathcal X$-approximation
if and only if $M$ admits an $[\mathcal X]$-preenvelope.
\end{remark}

\begin{definition}[{\cite[Definitions~3.6 and~3.8]{ASIdeal}}]
\label{int:special-precover}
Let $\mathscr I$ and $\mathscr J$ be two ideals
of $\C$.

(1) An $\mathscr I$-precover $f:X_n\to M$ of $M$
is called \emph{special} if there exists a
commutative diagram with $n$-exact rows
\[
\xymatrix{
  A_0 \ar[r] \ar[d]_{g}
  & A_1 \ar[r] \ar[d]
  & \cdots \ar[r]
  & A_n \ar[r] \ar[d]
  & M \ar@{=}[d] \\
  X_0 \ar[r]
  & X_1 \ar[r]
  & \cdots \ar[r]
  & X_n \ar[r]^{f}
  & M,
}
\]
where $g\in\mathscr I^\perp$ and the first $n$
squares form an $n$-pushout along $g$.
Dually, we can define special $\mathscr J$-preenvelopes.

(2) An $n$-ideal cotorsion pair $(\mathscr I,\mathscr J)$
is called \emph{complete} if any object in $\C$
admits a special $\mathscr I$-precover and a special
$\mathscr J$-preenvelope.
\end{definition}

In the following version of Salce's lemma, we show
that if $\mathscr I$ is precovering, then $\mathscr J$
is special preenveloping without the two closure
conditions in \cite[Theorem~5.5]{ASIdeal} and
\cite[Theorem~5.4]{WW}.
The dual assertion also holds.

\begin{proposition}\label{int:ideal-completeness}
Let $(\mathscr I,\mathscr J)$ be an $n$-ideal
cotorsion pair in $\C$. Then the following
statements are equivalent.

(1) $\mathscr I$ is precovering.

(2) $\mathscr J$ is preenveloping.

(3) $(\mathscr I,\mathscr J)$ is complete.
\end{proposition}

\begin{proof}
$(1)\Rightarrow(2)$.  Let $X$ be any object in $\C$ and let
\[
  X\longrightarrow I_1\longrightarrow\cdots
  \longrightarrow I_n\longrightarrow K
\]
be an injective $n$-block.
Since $\mathscr I$ is precovering, there exists
an $\mathscr I$-precover $f:A\to K$ of $K$.
By Proposition~\ref{pre:n-pushout-pullback}(2),
we have the following commutative diagram with
$n$-exact rows
\[
\xymatrix{
  X \ar[r]^{g} \ar@{=}[d]
  & Y_1 \ar[r] \ar[d]_{x}
  & \cdots \ar[r]
  & Y_n \ar[r] \ar[d]
  & A \ar[d]^{f} \\
  X \ar[r]
  & I_1 \ar[r]
  & \cdots \ar[r]
  & I_n \ar[r]
  & K
}
\]
where the last $n$ squares form an $n$-pullback
along $f$.

We claim that $g\in\mathscr J$.
Let $a:M\to N$ be any morphism in $\mathscr I$.
By Lemma~\ref{intr:balanced}, we have an exact
sequence
\[
  \C(N,K)\stackrel{\delta_N}{\longrightarrow}
  \En^1(N,X)\longrightarrow\En^1(N,I_1)=0.
\]
Hence, for any $\eta\in\En^1(N,X)$, there exists
a morphism $b:N\to K$ such that $\eta=\delta_N(b)$.
Note that $ba\in\mathscr I$.
Since $f$ is an $\mathscr I$-precover of $K$,
there exists a morphism $h:M\to A$ such that $ba=fh$. By the naturality of the connecting morphisms,
we have the following commutative diagram
\[
\xymatrix@C=3.5em{
  \C(N,K)
  \ar[r]^{\C(a,K)} \ar[d]_{\delta_N}
  & \C(M,K) \ar[d]^{\delta_M}
  & \C(M,A)
  \ar[l]_{\C(M,f)} \ar[d]^{\delta'_M} \\
  \En^1(N,X)
  \ar[r]^{\En^1(a,X)}
  & \En^1(M,X)
  & \En^1(M,X) \ar@{=}[l].
}
\]
Hence
\[
  a^*\eta=\En^1(a,X)\big[\delta_N(b)\big]
  =\delta_M(ba)=\delta_M(fh)=\delta'_M(h).
\]
By Lemma~\ref{intr:balanced},
we have an exact sequence
\[
  \C(M,A)\stackrel{\delta'_M}{\longrightarrow}
  \En^1(M,X)\stackrel{\En^1(M,g)}{\longrightarrow}
  \En^1(M,Y_1).
\]
Hence
\[
  \En^1(a,g)(\eta)
  =g_*a^*\eta
  =\En^1(M,g)\delta'_M(h)=0.
\]
Thus $g\in\mathscr I^\perp=\mathscr J$.

Let $c:X\to B$ be any morphism in $\mathscr J$.
By Lemma~\ref{intr:balanced}, we have the following
commutative diagram with exact rows
\[
\xymatrix@C=3em{
  \C(I_1,X)
  \ar[r] \ar[d]_{\C(I_1,c)}
  & \C(X,X)
  \ar[r]^{\delta_X} \ar[d]^{\C(X,c)}
  & \En^1(K,X)
  \ar[d]^{\En^1(K,c)} \\
  \C(I_1,B)
  \ar[r] \ar[d]_{\C(x,B)}
  & \C(X,B)
  \ar[r]^{\delta_B} \ar@{=}[d]
  & \En^1(K,B)
  \ar[d]^{\En^1(f,B)} \\
  \C(Y_1,B)
  \ar[r]^{\C(g,B)}
  & \C(X,B)
  \ar[r]^{\delta'_B}
  & \En^1(A,B).
}
\]
Since $f\in\mathscr I$ and $c\in\mathscr J$,
we have $\En^1(f,c)=0$. Hence
\[
\begin{aligned}
  \delta'_B(c)=\En^1(f,B)\delta_B(c)=\En^1(f,B)\En^1(K,c)\delta_X(1_X)=\En^1(f,c)\delta_X(1_X)=0.
\end{aligned}
\]
Thus there exists a morphism $d:Y_1\to B$
such that $c=dg$.
Hence $g$ is a $\mathscr J$-preenvelope of $X$.
Since $f\in\mathscr I={}^\perp\mathscr J$,
it follows from  the definition
that $g$ is a special $\mathscr J$-preenvelope of $X$.

$(2)\Rightarrow(1)$.
Dually, one can show that any object in $\C$
admits a special $\mathscr I$-precover.

Since (1) and (2) are equivalent, the above proof and its dual show that (1) implies (3).

$(3)\Rightarrow(1)$ and $(3)\Rightarrow(2)$
are clear.
\end{proof}

\begin{proposition}\label{int:gp-ideal-cotorsion}
The following statements are equivalent.

(1) Any object in $\C$ admits a right
$\G$-approximation.

(2) $[\G]$ is precovering.

(3) $([\G],\mathcal J_{\G})$ is a complete
hereditary $n$-ideal cotorsion pair in $\C$.

(4) $\mathcal J_{\G}$ is preenveloping and
${}^\perp\mathcal J_{\G}=[\G]$.
\end{proposition}

\begin{proof}
(1) $\Leftrightarrow$ (2) follows from
Remark~\ref{int:approximation-precover}.

$(2)\Rightarrow(3)$.
Let $f:A\to B$ be any morphism in
${}^\perp\mathcal J_{\G}$.
Then $\En^1(f,g)=0$ for any $g\in\mathcal J_{\G}$.
Since $B$ admits a right $\G$-approximation by (1),
it follows from 
Proposition~\ref{int:ideal-orthogonality} that
$f\in[\G]$.
Hence ${}^\perp\mathcal J_{\G}\subseteq[\G]$.
It follows from Remark~\ref{int:gp-orthogonal}
that $([\G],\mathcal J_{\G})$ is a hereditary
$n$-ideal cotorsion pair in $\C$.
Since $[\G]$ is precovering, the assertion follows
from Proposition~\ref{int:ideal-completeness}.

$(3)\Rightarrow(4)$ is clear.

$(4)\Rightarrow(2)$ follows from
Remark~\ref{int:gp-orthogonal} and
$(2)\Rightarrow(1)$ in
Proposition~\ref{int:ideal-completeness}.
\end{proof}

\begin{definition}\label{int:ideal-cotorsion-triple}
Let $\mathscr I$, $\mathscr J$ and $\mathscr K$
be three ideals of $\C$.

(1) The triple $(\mathscr I,\mathscr J,\mathscr K)$
is called an \emph{$n$-ideal cotorsion triple} if
both $(\mathscr I,\mathscr J)$ and
$(\mathscr J,\mathscr K)$ are $n$-ideal cotorsion
pairs in $\C$.

(2) An $n$-ideal cotorsion triple
$(\mathscr I,\mathscr J,\mathscr K)$ is called
\emph{complete} (respectively, \emph{hereditary})
if both $(\mathscr I,\mathscr J)$ and
$(\mathscr J,\mathscr K)$ are complete
(respectively, hereditary).
\end{definition}

\begin{theorem}\label{int:gp-gi-ideal-triple}
The following statements are equivalent.

(1) There exists an ideal $\mathscr J$ of $\C$
such that $([\G],\mathscr J,[\mathcal{GI}])$ is
a complete $n$-ideal cotorsion triple in $\C$.

(2) Any object in $\C$ admits a right
$\G$-approximation and a left $\mathcal{GI}$-approximation,
and $\mathcal J_{\G}=\mathcal J_{\mathcal{GI}}$.

Moreover, in this case,
$\mathscr J=\mathcal J_{\G}=\mathcal J_{\mathcal{GI}}$
and $([\G],\mathscr J,[\mathcal{GI}])$ is hereditary.
\end{theorem}

\begin{proof}
$(1)\Rightarrow(2)$.
Since both $([\G],\mathscr J)$ and
$(\mathscr J,[\mathcal{GI}])$ are $n$-ideal cotorsion
pairs in $\C$, it follows from
Remark~\ref{int:gp-orthogonal} and its dual that
\[
  \mathcal J_{\G}=[\G]^\perp
  =\mathscr J
  ={}^\perp[\mathcal{GI}]
  =\mathcal J_{\mathcal{GI}}.
\]

Since $([\G],\mathscr J,[\mathcal{GI}])$ is complete,
we have that $[\G]$ is precovering and
$[\mathcal{GI}]$ is preenveloping.
It follows from 
Proposition~\ref{int:gp-ideal-cotorsion} and its dual
that any object in $\C$ admits a right
$\G$-approximation and a left $\mathcal{GI}$-approximation.

$(2)\Rightarrow(1)$.
Let $\mathscr J=\mathcal J_{\G}=\mathcal J_{\mathcal{GI}}$.
By Proposition~\ref{int:gp-ideal-cotorsion} and its dual,
both $([\G],\mathscr J)$ and
$(\mathscr J,[\mathcal{GI}])$ are complete hereditary
$n$-ideal cotorsion pairs in $\C$.
Hence $([\G],\mathscr J,[\mathcal{GI}])$ is a complete
hereditary $n$-ideal cotorsion triple in $\C$.
\end{proof}

\begin{corollary}\label{int:finite-gp-gi-ideal-triple}
Assume that both $\Gpd M$ and $\Gid M$ are finite
for any object $M$ in $\C$.
Then $\mathcal J_{\G}=\mathcal J_{\mathcal{GI}}$ and
$([\G],\mathcal J_{\G},[\mathcal{GI}])$ is a complete
hereditary $n$-ideal cotorsion triple in $\C$.
Moreover, for any $M\in\C$, the following statements
are equivalent.

(1) $1_M\in\mathcal J_{\G}$.

(2) $\pd M<\infty$.

(3) $\operatorname{id}M<\infty$.
\end{corollary}

\begin{proof}
By Corollary~\ref{int:ideal-equality}, we have
$\mathcal J_{\G}=\mathcal J_{\mathcal{GI}}$.
It follows from Theorem~\ref{int:gp-approximation}
and its dual that any object in $\C$ admits a right
$\G$-approximation and a left $\mathcal{GI}$-approximation.
Hence $([\G],\mathcal J_{\G},[\mathcal{GI}])$ is a
complete hereditary $n$-ideal cotorsion triple in $\C$
by Theorem~\ref{int:gp-gi-ideal-triple}.

The equivalence of (1), (2) and (3) follows from Proposition~\ref{int:finite-pd} and Corollary~\ref{int:ideal-equality}.
\end{proof}

In the rest of this section, we assume that both
$\Gpd M$ and $\Gid M$ are finite for any object
$M$ in $\C$.

We denote by $\widehat{\Pp}$ (respectively
$\widehat{\mathcal I}$) the full subcategory of $\C$
consisting of all objects of finite projective
(respectively injective) dimension.
By Corollary~\ref{int:finite-gp-gi-ideal-triple},
we have $\mathcal J_{\G}=\mathcal J_{\mathcal{GI}}$.
For simplicity, we write
$\mathcal J=\mathcal J_{\G}=\mathcal J_{\mathcal{GI}}$.

\begin{remark}\label{int:finite-pd-ideal}
It follows from
Corollary~\ref{int:finite-gp-gi-ideal-triple} that
\[
  \widehat{\Pp}=\widehat{\mathcal I}
  =\{M\in\C\mid 1_M\in\mathcal J\}.
\]
Let $f:A\to B$ be any morphism in $[\widehat{\Pp}]$.
Then there exist morphisms $g:A\to M$ and $h:M\to B$
with $M\in\widehat{\Pp}$ such that $f=hg$.
Since $1_M\in\mathcal J$ and $\mathcal J$ is an ideal
of $\C$, we have $f=h1_Mg\in\mathcal J$.
Hence $[\widehat{\Pp}]=[\widehat{\mathcal I}]
  \subseteq\mathcal J$.
\end{remark}

It is natural to ask whether any morphism in
$\mathcal J$ factors through an object in
$\widehat{\Pp}$, that is, whether $\mathcal J=[\widehat{\Pp}]$.

\begin{lemma}\label{int:J-preenvelope}
Let $X$ be an object in $\C$. Then there exists an
$n$-exact sequence
\[
  X\stackrel{f}{\longrightarrow}M_1 
  \longrightarrow\cdots\longrightarrow M_n
  \longrightarrow Y
\]
with $Y\in\G$ such that the following hold.

(1) $f$ is a $\mathcal J$-preenvelope of $X$.

(2) For any $G\in\G$ and $i\geq 1$, we have an
exact sequence
\[
  0\longrightarrow\En^i(G,M_1)
  \longrightarrow\cdots\longrightarrow
  \En^i(G,M_n)\longrightarrow 0.
\]
\end{lemma}

\begin{proof}
Let $\Gpd X=m$ and let $p:G_X\to X$ be the right
$\G$-approximation of $X$ in
Theorem~\ref{int:gp-approximation}, where $p=1_X$
if $m=0$. Since $G_X\in\G$, it follows from
Proposition~\ref{pre:n-pushout-pullback}(1)
that we have the following commutative diagram
with $n$-exact rows
\[
\xymatrix{
  G_X \ar[r]^{x} \ar[d]_{p}
  & P_1 \ar[r] \ar[d]^{y}
  & \cdots \ar[r]
  & P_n \ar[r] \ar[d]
  & Y \ar@{=}[d] \\
  X \ar[r]^{f}
  & M_1 \ar[r]
  & \cdots \ar[r]
  & M_n \ar[r]
  & Y,
}
\]
where the first row is a projective $n$-block
in a complete projective $n$-resolution of $G_X$
and the first $n$ squares form an $n$-pushout
along $p$.

(1) Let $a:G'\to X$ be any morphism with $G'\in\G$.
Since $p$ is a right $\G$-approximation of $X$,
we have $a=pb$ for some $b:G'\to G_X$.
Hence $fa=fpb=yxb$.
Since $P_1\in\Pp$, it follows from
Proposition~\ref{ideal:gp-characterization}
that $f\in\mathcal J$. Let $g:X\to M$ be any morphism in $\mathcal J$.
By Lemma~\ref{intr:balanced}, we have the following
commutative diagram with exact rows
\[
\xymatrix@C=3em{
  \C(M_1,X)
  \ar[r]^{\C(f,X)} \ar[d]_{\C(M_1,g)}
  & \C(X,X)
  \ar[r]^{\delta_X} \ar[d]^{\C(X,g)}
  & \En^1(Y,X) \ar[d]^{\En^1(Y,g)} \\
  \C(M_1,M)
  \ar[r]^{\C(f,M)}
  & \C(X,M)
  \ar[r]^{\delta_M}
  & \En^1(Y,M).
}
\]
Since $Y\in\G$ and $g\in\mathcal J$, we have
$\En^1(Y,g)=0$. Hence
\[
  \delta_M(g)
  =\En^1(Y,g)\delta_X(1_X)=0.
\]
Thus there exists a morphism $h:M_1\to M$
such that $g=hf$.
Hence $f$ is a $\mathcal J$-preenvelope of $X$.

(2) Let $G$ be an object in $\G$.
By Lemma~\ref{intr:gp-hom-exact}(1), we have
$\En^i(G,P)=0$ for any $P\in\Pp$ and $i\geq 1$.
It follows from Theorem~\ref{int:gp-approximation}(3)
and Lemma~\ref{intr:balanced} by dimension shifting
that we have the following commutative diagram
\[
\xymatrix{
  \En^i(G,Y)
  \ar[r]^{\cong} \ar@{=}[d]
  & \En^{i+1}(G,G_X)
  \ar[r]^{\cong} \ar[d]^{\En^{i+1}(G,p)}
  & \En^{i+m+1}(G,K_m) \ar@{=}[d] \\
  \En^i(G,Y)
  \ar[r]^{\delta_i}
  & \En^{i+1}(G,X)
  \ar[r]^{\cong}
  & \En^{i+m+1}(G,K_m),
}
\]
where $K_m$ is the $m$th $n$-syzygy of $X$
in Theorem~\ref{int:gp-approximation}(3)
and $K_0=X$.
Hence $\delta_i$ is an isomorphism for any
$i\geq 1$. 

Since $f\in\mathcal J$ by (1) and $1_G\in[\G]$,
it follows from
Proposition~\ref{int:ideal-orthogonality}
that $\En^i(G,f)=\En^i(1_G,f)=0$ for any
$i\geq 1$.
By Lemma~\ref{intr:balanced}, we have an exact
sequence
\[
  \En^i(G,X)\stackrel{0}{\to}
  \En^i(G,M_1)
  \to\cdots\to
  \En^i(G,M_n)\to\En^i(G,Y)
  \stackrel{\delta_i}{\to}
  \En^{i+1}(G,X).
\]
Hence the assertion follows.
\end{proof}

\begin{theorem}\label{int:J-factorization}
Let $X$ be an object in $\C$. Then the following
statements are equivalent.

(1) $\mathcal J(X,M)=[\widehat{\Pp}](X,M)$ for
any $M\in\C$.

(2) $X$ admits a $\mathcal J$-preenvelope
$f:X\to L$ with $\pd L<\infty$.

(3) There exists an $n$-exact sequence
\[
  X\longrightarrow M_1
  \longrightarrow M_2\longrightarrow \cdots\longrightarrow M_n
  \longrightarrow Y
\]
with $\pd M_1<\infty$ and $Y\in\G$.

Moreover, if one of the above conditions holds,
then the $n$-exact sequence in (3) can be chosen
such that the sequence
\[
  0\longrightarrow\En^i(G,M_1)
  \longrightarrow\cdots\longrightarrow
  \En^i(G,M_n)\longrightarrow 0
\]
is exact for any $G\in\G$ and $i\geq 1$.
If $n=1$, then the above conditions always hold.
If $n=2$, then we may further assume that
$\pd M_2<\infty$.
\end{theorem}

\begin{proof}
$(1)\Rightarrow(2)$.
By Lemma~\ref{int:J-preenvelope}(1), there exists
a $\mathcal J$-preenvelope $f':X\to M'_1$ of $X$.
By (1), we have
\[
  f'\in\mathcal J(X,M'_1)
  =[\widehat{\Pp}](X,M'_1).
\]
Hence there exist morphisms $f:X\to L$ and
$a:L\to M'_1$ with $\pd L<\infty$ such that
$f'=af$.
By Remark~\ref{int:finite-pd-ideal}, we have
$f\in\mathcal J$.

Let $h:X\to M$ be any morphism in $\mathcal J$.
Since $f'$ is a $\mathcal J$-preenvelope of $X$,
we have the following commutative diagram
\[
\xymatrix{
  X \ar[r]^{f} \ar[d]_{h} \ar[dr]^{f'}
  & L \ar[d]^{a} \\
  M
  & M'_1 \ar[l]_{b}.
}
\]
Hence $h=bf'=baf$.
Thus $f$ is a $\mathcal J$-preenvelope of $X$.

$(2)\Rightarrow(3)$.
If $n=1$, then (3) always holds by
Lemma~\ref{int:J-preenvelope} and
Proposition~\ref{int:finite-pd}.  Now assume that $n\geq 2$.
By Lemma~\ref{int:J-preenvelope}, we have an
$n$-exact sequence
\[
  X\stackrel{f'}{\longrightarrow}M_1
  \stackrel{d}{\longrightarrow}M_2
  \longrightarrow\cdots\longrightarrow M_n
  \longrightarrow Y,
\]
where $Y\in\G$ and $f'$ is a $\mathcal J$-preenvelope
of $X$. Moreover, for any $G\in\G$ and $i\geq 1$,
we have an exact sequence
\[
  0\longrightarrow\En^i(G,M_1)
  \longrightarrow\cdots\longrightarrow
  \En^i(G,M_n)\longrightarrow 0.
\]
Since both $f':X\to M_1$ and $f:X\to L$ are
$\mathcal J$-preenvelopes of $X$, there exist
morphisms $a:L\to M_1$ and $b:M_1\to L$ such that
$f'=af$ and $f=bf'$.
It follows from the direct sum of the above
$n$-exact sequence and the split $n$-exact sequence
\[
  0\longrightarrow L
  \stackrel{1}{\longrightarrow}L
  \longrightarrow 0\longrightarrow\cdots
  \longrightarrow 0
\]
that we have an $n$-exact sequence
\[
  X\stackrel{\left[\begin{smallmatrix}
    0\\f'
  \end{smallmatrix}\right]}{\longrightarrow}
  L\oplus M_1
  \stackrel{\left[\begin{smallmatrix}
    1&0\\0&d
  \end{smallmatrix}\right]}{\longrightarrow}
  L\oplus M_2
  \longrightarrow M_3\longrightarrow\cdots
  \longrightarrow M_n\longrightarrow Y.
\]
Here and in what follows, the terms
$M_3,\ldots,M_n$ are omitted if $n=2$.
Note that
\[
  \left[\begin{smallmatrix}
    1&0\\-a&1
  \end{smallmatrix}\right]
  \left[\begin{smallmatrix}
    1&b\\0&1
  \end{smallmatrix}\right]
  \left[\begin{smallmatrix}
    0\\f'
  \end{smallmatrix}\right]
  =
  \left[\begin{smallmatrix}
    f\\0
  \end{smallmatrix}\right].
\]
Hence the above $n$-exact sequence is isomorphic to
\[
  X\stackrel{\left[\begin{smallmatrix}
    f\\0
  \end{smallmatrix}\right]}{\longrightarrow}
  L\oplus M_1
  \stackrel{[u\;v]}{\longrightarrow}
  L\oplus M_2
  \longrightarrow M_3\longrightarrow\cdots
  \longrightarrow M_n\longrightarrow Y.
\]
Since $[0\;1]\left[\begin{smallmatrix}
  f\\0
\end{smallmatrix}\right]=0$, it follows from the
weak cokernel property of $[u\;v]$ that there
exists a morphism $t:L\oplus M_2\to M_1$
such that $t[u\;v]=[0\;1]$.
Hence $tu=0$ and $tv=1_{M_1}$.
Thus we have the following commutative diagram
of complexes
\[
\xymatrix@C=2.5em@R=2.5em{
  0 \ar[r] \ar[d]
  & M_1 \ar[r]^{1}
    \ar[d]_{\left[\begin{smallmatrix}
      0\\1
    \end{smallmatrix}\right]}
  & M_1 \ar[r] \ar[d]^{v}
  & 0 \ar[r] \ar[d]
  & \cdots \ar[r]
  & 0 \ar[d] \\
  X \ar[r]^-{\left[\begin{smallmatrix}
    f\\0
  \end{smallmatrix}\right]} \ar[d]
  & L\oplus M_1
    \ar[r]^{[u\;v]} \ar[d]_{[0\;1]}
  & L\oplus M_2 \ar[r] \ar[d]^{t}
  & M_3 \ar[r] \ar[d]
  & \cdots \ar[r]
  & Y \ar[d] \\
  0 \ar[r]
  & M_1 \ar[r]^{1}
  & M_1 \ar[r]
  & 0 \ar[r]
  & \cdots \ar[r]
  & 0.
}
\]
Note that
\[
  [0\;1]\left[\begin{smallmatrix}
    0\\1
  \end{smallmatrix}\right]
  =tv=1_{M_1}.
\]
Hence the composition of the two chain maps
is the identity.
Since $\C$ has split idempotents, the second row
is isomorphic to the direct sum of the first row
and a complex
\[
  X\stackrel{f}{\longrightarrow}L
  \longrightarrow M\longrightarrow M_3
  \longrightarrow\cdots\longrightarrow M_n
  \longrightarrow Y,
\]
which is an $n$-exact sequence.
Here $L\oplus M_2\cong M\oplus M_1$. Since $\En^i(G,-)$ is additive, it follows from
Lemma~\ref{int:J-preenvelope}(2) that
\[
  0\to\En^i(G,L)
  \to\En^i(G,M)
\to \En^i(G,M_3)
 \to\cdots\to
  \En^i(G,M_n)\to 0
\]
is exact for any $G\in\G$ and $i\geq 1$.
Hence (3) holds.

$(3)\Rightarrow(1)$. By (3), we have an $n$-exact sequence
\[
  X\stackrel{g}\longrightarrow M_1
  \longrightarrow M_2\longrightarrow \cdots\longrightarrow M_n
  \longrightarrow Y
\]
with $\pd M_1<\infty$ and $Y\in\G$. Hence, we have $g\in\mathcal J$
by Remark~\ref{int:finite-pd-ideal}.
Let $h:X\to M$ be any morphism in $\mathcal J$.
By Lemma~\ref{intr:balanced}, we have the following
commutative diagram with exact rows
\[
\xymatrix@C=3em{
  \C(M_1,X)
  \ar[r]^{\C(g,X)} \ar[d]_{\C(M_1,h)}
  & \C(X,X)
  \ar[r]^{\delta_X} \ar[d]^{\C(X,h)}
  & \En^1(Y,X) \ar[d]^{\En^1(Y,h)} \\
  \C(M_1,M)
  \ar[r]^{\C(g,M)}
  & \C(X,M)
  \ar[r]^{\delta_M}
  & \En^1(Y,M).
}
\]
Since $Y\in\G$ and $h\in\mathcal J$, we have
$\En^1(Y,h)=0$. Hence
\[
  \delta_M(h)
  =\En^1(Y,h)\delta_X(1_X)=0.
\]
Thus there exists a morphism $a:M_1\to M$
such that $h=ag$.
Hence $g$ is a $\mathcal J$-preenvelope of $X$.
Since $\pd M_1<\infty$, we have
$\mathcal J(X,M)\subseteq[\widehat{\Pp}](X,M)$.
The reverse inclusion follows from
Remark~\ref{int:finite-pd-ideal}.

It follows from the proof of $(2)\Rightarrow(3)$
that the $n$-exact sequence in (3) can be chosen
as desired and that the above conditions always
hold if $n=1$.

Finally, assume that $n=2$ and one of the above
conditions holds. By the proof of
$(2)\Rightarrow(3)$, we may assume that
\[
  \En^1(G,M_1)\cong\En^1(G,M_2)
\]
for any $G\in\G$.
Since $\pd M_1<\infty$, it follows from
Proposition~\ref{int:finite-pd} that
$\En^1(G,M_1)=0$ for any $G\in\G$.
Hence $\pd M_2<\infty$ by
Proposition~\ref{int:finite-pd}.
\end{proof}

It follows from Theorem~\ref{int:J-factorization}
that $\mathcal J=[\widehat{\Pp}]$ if and only if
for any object $X$ in $\C$, there exists an
$n$-exact sequence
\[
  X\longrightarrow M_1\longrightarrow\cdots
  \longrightarrow M_n\longrightarrow Y
\]
with $\pd M_1<\infty$ and $Y\in\G$.

\begin{theorem}\label{int:J-syzygy-factorization}
Assume that $n\geq 2$. Let $M$ be an object in
$\C$ and let $\Omega_n M$ be a first $n$-syzygy
of $M$. Then the following statements are equivalent.

(1) $\mathcal J(\Omega_n M,N)
=[\widehat{\Pp}](\Omega_n M,N)$ for any $N\in\C$.

(2) There exists an $n$-exact sequence
\[
  L\longrightarrow M_{n-1}\longrightarrow\cdots
  \longrightarrow M_1\longrightarrow G
  \stackrel{f}{\longrightarrow}M
\]
with $\pd L<\infty$ and $G\in\G$, where $f$
is a right $\G$-approximation of $M$.
\end{theorem}

\begin{proof}
$(1)\Rightarrow(2)$.
By Theorem~\ref{int:J-factorization} and
Lemma~\ref{int:gp-comparison}(1), we have the
following commutative diagram with $n$-exact rows
\[
\xymatrix{
  \Omega_n M \ar[r] \ar@{=}[d]
  & X_{n-1} \ar[r] \ar[d]
  & \cdots \ar[r]
  & X_0 \ar[r] \ar[d]
  & Y \ar[d]^{a} \\
  \Omega_n M \ar[r]
  & P_{n-1} \ar[r]
  & \cdots \ar[r]
  & P_0 \ar[r]^{p}
  & M,
}
\]
where $\pd X_{n-1}<\infty$, $Y\in\G$ and the
second row is a projective $n$-block of $M$.  It follows from
Proposition~\ref{pre:n-pushout-pullback}(2)
that we have an $n$-exact sequence
\[
  X_{n-1}\longrightarrow X_{n-2}\oplus P_{n-1}
  \longrightarrow\cdots\longrightarrow X_0\oplus P_1
  \longrightarrow Y\oplus P_0
  \stackrel{[a\;p]}{\longrightarrow}M.
\]
Let $L=X_{n-1}$, $M_i=X_{i-1}\oplus P_i$
for $1\leq i\leq n-1$, $G=Y\oplus P_0$ and
$f=[a\;p]$.
Clearly, $\pd L<\infty$ and $G\in\G$.  Let $G'$ be any object in $\G$.
Since $\pd L<\infty$, we have $\En^1(G',L)=0$
by Proposition~\ref{int:finite-pd}.
It follows from Lemma~\ref{intr:balanced} that
we have an exact sequence
\[
  \C(G',G)
  \stackrel{\C(G',f)}{\longrightarrow}
  \C(G',M)\longrightarrow\En^1(G',L)=0.
\]
Hence $\C(G',f)$ is epic.
Thus $f$ is a right $\G$-approximation of $M$.
Hence (2) holds.

$(2)\Rightarrow(1)$.
By the projectivity of the $P_i$ and the
$n$-kernel property of the $n$-exact sequence
in (2), we have the following commutative diagram
with $n$-exact rows
\[
\xymatrix@C=2em@R=2em{
  \Omega_n M \ar[r] \ar[d]
  & P_{n-1} \ar[r] \ar[d]
  & \cdots \ar[r]
  & P_1 \ar[r] \ar[d]
  & P_0 \ar[r]^{p} \ar[d]
  & M \ar@{=}[d] \\
  L \ar[r]
  & M_{n-1} \ar[r]
  & \cdots \ar[r]
  & M_1 \ar[r]
  & G \ar[r]_{f}
  & M,
}
\]
where the first row is a projective $n$-block
of $M$.
By Proposition~\ref{pre:n-pushout-pullback}(1),
we have an $n$-exact sequence
\[
  \Omega_n M\longrightarrow P_{n-1}\oplus L
  \longrightarrow P_{n-2}\oplus M_{n-1}
  \longrightarrow\cdots\longrightarrow
  P_0\oplus M_1\longrightarrow G.
\]
Since $\pd(P_{n-1}\oplus L)<\infty$ and $G\in\G$,
it follows from Theorem~\ref{int:J-factorization}
that
\[
  \mathcal J(\Omega_n M,N)
  =[\widehat{\Pp}](\Omega_n M,N)
\]
for any $N\in\C$.
Hence (1) holds.
\end{proof}

\begin{corollary}\label{int:J-approximation-sequences}
Assume that $n\geq 2$ and
$\mathcal J=[\widehat{\Pp}]$.
Then for any object $M$ in $\C$, there exist
two $n$-exact sequences
\[
  L\longrightarrow M_{n-1}\longrightarrow\cdots
  \longrightarrow M_1\longrightarrow G
  \stackrel{f}{\longrightarrow}M
\]
and
\[
  M\stackrel{g}{\longrightarrow}L'
  \longrightarrow M'_2\longrightarrow\cdots
  \longrightarrow M'_n\longrightarrow G'
\]
with $L,L'\in\widehat{\Pp}$ and $G,G'\in\G$,
where $f$ is a right $\G$-approximation of $M$
and $g$ is a left $\widehat{\Pp}$-approximation
of $M$.
\end{corollary}

\begin{proof}
By Theorems~\ref{int:J-syzygy-factorization}
and~\ref{int:J-factorization}, we have the above
two $n$-exact sequences, where $f$ is a right
$\G$-approximation of $M$.
It follows from the proof of $(3)\Rightarrow(1)$
in Theorem~\ref{int:J-factorization} that $g$ is
a $\mathcal J$-preenvelope of $M$.
Since $\mathcal J=[\widehat{\Pp}]$, it follows
from Remark~\ref{int:approximation-precover}
that $g$ is a left $\widehat{\Pp}$-approximation
of $M$.
\end{proof}

\begin{remark}\label{int:rem-closing}
(1) When $n=1$, we always have $\mathcal J=[\widehat{\Pp}]$ by
Theorem~\ref{int:J-factorization}, so
$([\G],[\widehat{\Pp}],[\mathcal{GI}])$ is a complete hereditary ideal
cotorsion triple in $\C$.

(2) For $n\geq 2$, the condition $\mathcal J=[\widehat{\Pp}]$ holds
nontrivially in Example~\ref{quiver}: there every object $M\in\C$
satisfies $\Gpd M\leq 1$ and $\Gid M\leq 1$,
$\Pp\subsetneq\widehat{\Pp}=\add(\Lambda\oplus I)\subsetneq\C$ (as
$\pd I=1$), and Theorem~\ref{int:J-factorization}(3) holds for every
indecomposable object in $\C$. In general, for $n\geq 2$, it remains open
whether $\mathcal J=[\widehat{\Pp}]$ always holds when both $\Gpd M$ and
$\Gid M$ are finite for all $M\in\C$.
\end{remark}

\end{document}